\documentclass[11pt,reqno]{article}
\usepackage{authblk}
\usepackage{amsmath}
\usepackage{amsfonts,amsthm,amssymb}
\usepackage{mathabx}
\usepackage{bm}
\usepackage{amscd}
\usepackage{t1enc}
\usepackage[mathscr]{eucal}
\usepackage{indentfirst}
\usepackage{graphicx}
\usepackage{graphics}
\usepackage{pict2e}
\usepackage{epic}
\numberwithin{equation}{section}
\usepackage{geometry}
\usepackage{fullpage}
\usepackage{epstopdf} 
\usepackage[colorlinks,linkcolor=blue]{hyperref}
\usepackage[capitalise,noabbrev]{cleveref}
\usepackage{todonotes}
\usepackage{verbatim} 
\usepackage{cite}
\crefformat{equation}{(#2#1#3)}
\crefmultiformat{equation}{(#2#1#3)}{ and~(#2#1#3)}{, (#2#1#3)}{ and~(#2#1#3)}
\crefrangeformat{equation}{(#3#1#4) to~(#5#2#6)}
\usepackage[normalem]{ulem}

\allowdisplaybreaks

\theoremstyle{plain}
\newtheorem{Thm}{Theorem}[section]
\newtheorem*{Thm*}{Theorem}
\newtheorem{Lem}[Thm]{Lemma}
\newtheorem{Cor}[Thm]{Corollary}
\newtheorem{Prop}[Thm]{Proposition}

\theoremstyle{definition}

\newtheorem{Rem}[Thm]{Remark}
\newtheorem{?}[Thm]{Problem}

\newcommand{\R}{\mathbb{R}}
\newcommand{\eps}{\varepsilon}

\newcommand{\diver}{\text{div}}

\newcommand{\x}{v}

\renewcommand{\xi}{v}
\title{Vanishing dissipation limit of planar contact discontinuities for the Navier-Stokes-Fourier system in $\mathbb{R}^3$}

\author{Guiqiong Gong$^1$}
\author{Lin He$^2$}
		\author{Lingjun Liu\thanks{Corresponding author.} $^3$ }
		\author{Shu Wang$^3$}
		\affil{\begin{center}
				\footnotesize
	
				\vspace{0.07cm}
				 $ ^1 $ School of Mathematics, Southwest Jiaotong University, Chengdu 611756,
				P.R.China.\\ 
				 E-mail:gqgong@swjtu.edu.cn  \ (G. Gong)\\
	
				\vspace{0.07cm}
					 $ ^2 $  School of Mathematics, Sichuan University, Chengdu 610065,
					 P.R.China.\\ 
				 E-mail: lin\_he@scu.edu.cn
                  \ (L. He)\\
                  				\vspace{0.07cm}
				
		$^3$  School of Mathematics, Statistics and Mechanics, Beijing University of Technology, Beijing 100124, P.R.China.\\  E-mail: lingjunliu@bjut.edu.cn \ (L. Liu),  wangshu@bjut.edu.cn \ (S. Wang)				\vspace{-1cm}		
		\end{center}
		}
		
\date{}
\begin{document}
  \maketitle
  
\begin{abstract}
We prove the vanishing dissipation limit of global strong solutions to the compressible Navier-Stokes-Fourier system in $\mathbb{R}^3$ toward a small planar Euler contact discontinuity as viscosity and heat conductivity vanish at the same rate $\eps\rightarrow 0$. The initial data consist of a smooth planar contact layer plus a three-dimensional perturbation that is small in the rescaled $H^4(\mathbb{R}^3)$ norm, without any $L^1$ integrability or zero excess mass condition. Using the whole-space stability estimates, we determine the sharp two-sided time window governing the limit: uniform convergence to the nonlinear diffusion profile $V^\eps$ holds on $[h_\eps,\infty)\times\mathbb{R}^3$ if and only if $h_\eps/\eps \to \infty$. Under the lower-time condition $\eps T_\eps \to 0$, for each fixed $d>0$, uniform convergence to the Euler step $U^C$ on $[h_\eps, T_\eps]\times\{|x_1| \ge d\}$ holds. We also compute the exact leading local $L^p$ error ($1 \le p < \infty$) on bounded cylinders symmetric about the contact plane, uniformly on intervals $[h, T_\eps]$ with fixed $h>0$ and $\eps T_\eps\to0$. We also identify the leading entropy production, proportional to $\sqrt{\eps/t}$ per unit area of the contact plane, and its order-$\eps$ correction from the initial entropy excess and a nonzero normal dipole.
\end{abstract}

\medskip 


\tableofcontents

\section{Introduction}\label{sec:intro}

Consider a heat-conducting polytropic gas in $(0,\infty)\times\R^3$ with density $\rho$, velocity $u \in \R^3$, and temperature $\theta$. For $0 < \eps \le 1$, the compressible Navier-Stokes-Fourier (NSF) system reads
\begin{equation}\label{eq:nsf}
\left\{\begin{aligned}
\partial_t\rho + \diver(\rho u) &= 0,\\
\partial_t(\rho u) + \diver(\rho u \otimes u) + \nabla p &= \eps \diver S(u),\\
\partial_t E + \diver\bigl((E + p)u\bigr) &= \eps \diver\bigl(S(u)u + \kappa\nabla\theta\bigr),
\end{aligned}\right.
\end{equation}
where
\begin{gather*}
p = R\rho\theta, \qquad E = \rho\left(c_v\theta + \frac{|u|^2}{2}\right), \qquad c_p = c_v + R,\\
S(u) = \mu\bigl(\nabla u + \nabla u^\top\bigr) + \lambda(\diver u)I, \qquad Q(u) = S(u) : \nabla u.
\end{gather*}
Here $R, c_v, \mu, \kappa$ are fixed positive constants, $2\mu + 3\lambda \ge 0$, and $\nu = 2\mu + \lambda > 0$. For smooth positive solutions, the specific entropy $s = c_v\log\theta - R\log\rho$ satisfies
\begin{equation}\label{eq:entropy}
\partial_t(\rho s) + \diver(\rho s u) = \eps\kappa\Delta\log\theta + \eps\left(\frac{Q(u)}{\theta} + \kappa|\nabla\log\theta|^2\right).
\end{equation}

The asymptotic limiting behavior of elementary wave solutions is a central topic in the study of wave phenomena for the compressible Euler equations; these elementary waves include shock waves, rarefaction waves, and contact discontinuities. In one space dimension, the nonlinear stability of small viscous contact waves under a zero excess mass condition was established in \cite{HMX}. The same work showed that diffusive spreading approximates an Euler contact discontinuity on finite time intervals while preventing convergence to the fixed step as $t\to\infty$ at fixed dissipation. For systems with artificial viscosity, pointwise estimates for perturbations of a contact wave were obtained in \cite{LX,XZ}. For the compressible Navier--Stokes equations, the diffusion waves generated by nonzero excess mass in the Cauchy problem were accounted for in \cite{HXY}. 

For the free boundary problem, the asymptotic behavior of the solutions toward the contact discontinuity for the one-dimensional compressible Navier--Stokes equations was investigated in \cite{HZ2003}. The stability of contact discontinuity for compressible Navier-Stokes equations was treated in \cite{HMS}, and then \cite{HWZFree} extended \cite{HMS} to the stability of a weak contact wave for a general gas. Significant progress has also been made in understanding the asymptotic behavior of composite waves; see \cite{QWTransonic, QWInflow, QWWFree}.

There is already a rich literature on the one-dimensional compressible Navier--Stokes equations. For a strong contact discontinuity, Ma treated the case in which viscosity is of higher order than heat conductivity \cite{Ma2010} and subsequently the case in which the two coefficients have the same order \cite{Ma2012}. In that regime, \cite{Liang2013} obtained a convergence rate away from the discontinuity and improved it for small contact strength. At fixed dissipation, the decay estimates for perturbations with zero and nonzero excess mass were sharpened in \cite{YangZero} and \cite{YangNonzero}, respectively. For general localized perturbations, the optimal $L^\infty$ decay rate $(1+t)^{-1/2}$ was obtained in \cite{LQWX}. Optimal decay estimates were established both with and without the zero excess mass condition in \cite{LWX}. For a contact wave between two rarefaction waves, large-time stability was proved in \cite{HLM}, and periodic perturbations of the far-field states were treated in \cite{LDWX}. The limit to this composite Riemann solution was justified for smooth viscous approximations in \cite{HWY}. For piecewise smooth solutions with the Riemann initial data themselves, convergence away from the initial line and the contact was established in \cite{HJW}. Recently, the time-asymptotic stability of a generic combination of a rarefaction, a viscous contact wave and a viscous shock to the one-dimensional compressible NSF system was established in \cite{KVWGeneric25} by using the method of $a$-contraction with shifts and relative entropy.

The relative entropy method was used in \cite{VW} to prove a one-dimensional zero heat conductivity limit to a contact discontinuity for well-prepared data without a smallness restriction on the wave strength, showing the dominant role of heat conduction. On the three-dimensional torus $\mathbb{T}^3$, the stability and uniqueness of a planar contact discontinuity without tangential shear among vanishing dissipation limits were proved under constitutive assumptions suited to weak solutions \cite{KVW}. The corresponding selection problem for more general Euler entropy waves with constant pressure and velocity was studied in \cite{FLV}. The vanishing viscosity limit to the planar rarefaction waves for the 3D NSF system on $\R\times\mathbb T^2$ was proved in \cite{LWWRare} by constructing hyperbolic wave approximations, and convergence in the energy norm was established for weak solutions in a cylinder with inflow and outflow in \cite{FNRare}. The vanishing viscosity limit to planar rarefaction waves with vacuum for the three-dimensional full compressible Navier--Stokes equations with temperature-dependent transport coefficients was studied in \cite{HLWX2024}.

For the cutoff Boltzmann equation, \cite{HYBoltzContact} and \cite{HWYBoltzContact} showed large-time stability and hydrodynamics limit of a contact discontinuity, respectively. For the hydrodynamic limit of the Boltzmann or Landau equation for a full Riemann solution---the superposition of all three wave patterns---we can refer to \cite{HWWYBoltzRiemann} and references therein. For the bipolar Vlasov--Poisson--Boltzmann system, the large-time stability of the superposition of a viscous contact wave with two rarefaction waves was established in \cite{LWWBipolarContact}. For the Coulomb Landau equation in one space dimension, the stability of viscous contact waves was proved in \cite{DYYLandauContact}, with its corresponding small-Knudsen limit further investigated in \cite{DYLandauContact}. \cite{DHLXLandauEntropy} establishes nonlinear asymptotic stability and optimal decay rates of entropy waves for the Landau equation with physical Coulomb interactions under general perturbations.

At fixed dissipation, \cite{DHLX} addresses the stability of planar viscous contact waves in Eulerian coordinates on $\R\times\mathbb T^2$. In the whole space $\R^3$, \cite{HLWX} proved global nonlinear stability of planar viscous contact waves under small $H^4(\R^3)$ perturbations, with neither $L^1$ integrability nor zero excess mass assumptions imposed (see also \cite{LL2026}, which constructs an evolving planar background  generated by a large integrable one-dimensional perturbation). Motivated by the stability framework in \cite{HLWX}, we investigate the vanishing dissipation limit together with its multi-scale asymptotics in $\R^3$.

\subsection{The planar contact discontinuity and the initial data}
In the frame of the common end-state velocity, fix two positive equilibrium states $U_\pm = (\rho_\pm, 0, \theta_\pm)$ with
\[
R\rho_-\theta_- = R\rho_+\theta_+ = p_*, \qquad \delta = |\rho_+ - \rho_-| + |\theta_+ - \theta_-| > 0,
\]
where $(\rho_\pm, \theta_\pm)$ lie in a fixed small relatively compact neighborhood of a positive reference state and do not depend on $\eps$. Write $x_\perp = (x_2, x_3)$ and define the stationary planar Euler contact discontinuity $U^C $ by
\begin{align}\label{UC}
U^C(x_1)= (\rho^C, 0, \theta^C)(x_1) =
\begin{cases}
U_-, & x_1 < 0,\\
U_+, & x_1 > 0.
\end{cases}
\end{align}
Its normal fluxes of mass, momentum, energy, and entropy are $(0, p_* e_1, 0, 0)$ on both sides of $\{x_1 = 0\}$.

Put $a = \kappa/c_p$ and let $\Xi$ be the unique positive strictly monotone solution of
\begin{equation}\label{eq:profile}
a\left(\frac{\Xi'}{\Xi}\right)' + \frac{z}{2}\Xi' = 0, \qquad \Xi(-\infty) = \rho_-, \qquad \Xi(+\infty) = \rho_+.
\end{equation}
In unit dissipation variables $(\tau, y)$ with $z = y_1/\sqrt{1+\tau}$, define the approximate planar contact wave $\widetilde{U} = (\widetilde\rho, \widetilde u e_1, \widetilde\theta)$ by
\begin{equation}\label{eq:approx}
\widetilde\rho = \Xi(z), \qquad
\widetilde u = -a\,\frac{\partial_{y_1}\widetilde\rho}{\widetilde\rho^2}, \qquad
\widetilde\theta = \frac{p_*}{R\widetilde\rho} - \frac{\widetilde u^2}{2c_v}.
\end{equation}
Let $U_b(\tau, y_1) = (\rho_b, u_b e_1, \theta_b)$ be the exact one-dimensional unit dissipation NSF solution with $U_b(0, y_1) = \widetilde{U}(0, y_1)$. The leading physical diffusion profile and its width are
\[
V(z) = \left(\Xi(z),\, 0,\, \frac{p_*}{R\Xi(z)}\right), \qquad
\ell_\eps(t) = \sqrt{\eps(t+\eps)}, \qquad
V^\eps(t,x) = V\bigl(x_1/\ell_\eps(t)\bigr).
\]
Fixing the origin in \eqref{eq:profile} sets the normal position of the layer, which enters the first moment $m_C$ in Section~\ref{sec:entropy}.

The three-dimensional initial data are prescribed in primitive variables by
\begin{equation}\label{eq:data}
\begin{split}
U_0^\eps(x) &= \widetilde{U}(0, x_1/\eps) + f_0^\eps(x),\ \ \
B_\eps^2 = \sum_{|\beta| \le 4} \eps^{2|\beta| - 3} \|\partial_x^\beta f_0^\eps\|_{L^2(\R^3)}^2.
\end{split}
\end{equation}
For example, take $f_0^\eps(x) = b\,\Phi(x/\eps)$ with $\Phi \in H^4(\R^3)$. Then $B_\eps = |b|\,\|\Phi\|_{H^4(\R^3)}$, independent of $\eps$, and this ansatz may depend arbitrarily on the transverse variables $x_\perp$. On a fixed macroscopic scale, $f_0^\eps(x) = b\,\eps^{3/2}\Phi(x)$ satisfies \eqref{eq:data}, whereas a fixed nonzero
macroscopic perturbation violates a uniform bound on $B_\eps$. We do not assume any integrability beyond the $H^4(\R^3)$ regularity of the rescaled profile $\Phi$.

\subsection{Main results}
\begin{Thm}[Uniform layer approximation and sharp time windows]\label{thm:main}
Let $\delta_*, b_*, C_0 > 0$ be constants, depending only on the state neighborhood and the physical coefficients, such that the following holds. For $0 < \delta \le \delta_*$ and $B_\eps \le b_*$, the Cauchy problem \eqref{eq:nsf}--\eqref{eq:data} admits a unique global strong solution $U^\eps$. This solution lies in the rescaled perturbation framework of Section~\ref{sec:fixed} and remains in a compact subset of $\{\rho > 0,\, \theta > 0\}$ that is uniform in $\eps$. The exponents governing the decay rates are 
\begin{align}\label{eq:exponents}
\eta = C_0\sqrt{\delta} < 1/8,\ \ \ \alpha = 1/4 - \eta.
\end{align}
 Then for all $t \ge 0$,
\begin{equation}\label{eq:inner}
\|U^\eps(t) - V^\eps(t)\|_{L^\infty(\R^3)}
\le C\Bigl(B_\eps(1+t/\eps)^{-\alpha} + \sqrt{\delta}\,(1+t/\eps)^{-11/16} + \delta(1+t/\eps)^{-1/2}\Bigr).
\end{equation}
Furthermore, for every sequence $h_\eps \ge 0$,
\begin{equation}\label{eq:inneriff}
\lim_{\eps\rightarrow 0}\,\sup_{t \ge h_\eps}\|U^\eps(t) - V^\eps(t)\|_\infty = 0
\qquad\text{if and only if}\qquad h_\eps/\eps \longrightarrow \infty.
\end{equation}
In addition, if $h_\eps/\eps \to \infty$, $h_\eps \le T_\eps \le \infty$, and $d > 0$ is fixed, then
\begin{equation}\label{eq:outeriff}
\lim_{\eps\rightarrow 0}\,\sup_{h_\eps \le t \le T_\eps}\,\sup_{|x_1| \ge d,\, x_\perp \in \R^2} |U^\eps(t,x) - U^C(x_1)| = 0
\qquad\text{if and only if}\qquad \eps T_\eps \longrightarrow 0.
\end{equation}
Finally, if $h_\eps/\eps \to \infty$, for every sequence $N_\eps \to \infty$ the convergence to $U^C$ is uniform on $\{t \ge h_\eps,\, |x_1| \ge N_\eps \ell_\eps(t)\}$.
\end{Thm}

\begin{Rem}\label{rem:two-sided}
The two conditions \eqref{eq:inneriff} and \eqref{eq:outeriff} govern opposite ends of $[h_\eps, T_\eps]$. At times $t = O(\eps)$, one samples the exact planar solution at finite rescaled time $\tau$, where the normal velocity correction $\widetilde u$ is of order $O(1)$. At times $t = O(\eps^{-1})$, the diffusive width $\ell_\eps(t)$ reaches order $O(1)$, so the Gaussian layer extends to any fixed distance $d > 0$. Section~\ref{sec:limit} also computes the sharp local $L^p$ error across $[h, T_\eps]$ (Proposition~\ref{prop:sharp-Lp}) and shows that a short initial evolution removes the initial velocity layer from $t = 0$ (Corollary~\ref{cor:prepared}).
\end{Rem}

In Section~\ref{sec:entropy}, we also obtain a two-term asymptotic expansion for the nonnegative entropy production measure $\Sigma^\eps$ from \eqref{eq:entropy}: at leading order,
\[
\eps^{-1/2}\Sigma^\eps \rightharpoonup^* J_C\,t^{-1/2}\,\mathrm{d}t\otimes\delta_{x_1=0}\otimes\mathrm{d}x_\perp, \qquad
J_C = \kappa\int_\R \left(\frac{\Xi'(z)}{\Xi(z)}\right)^2\mathrm{d}z,
\]
locally on $[0,\infty)\times\R^3$ (Theorem~\ref{thm:leading}), while at order $\eps$ the remainder splits into the initial entropy excess $-\mathcal{I}_0\Lambda_0$ and a nonzero normal dipole $-m_C\,\mathrm{d}t\otimes\delta'_{x_1=0}\otimes\mathrm{d}x_\perp$ (Proposition~\ref{prop:next}).

The vanishing dissipation limit toward a planar contact discontinuity in $\R^3$ presents four main difficulties:
\begin{enumerate}
\item {Two-sided sharp time window ($h_\eps/\eps \to \infty$ and $\eps T_\eps \to 0$).} Unlike a centered rarefaction fan, a viscous contact layer spreads diffusively at width $\ell_\eps(t) = \sqrt{\eps(t+\eps)}$. For short times $t = O(\eps)$, the exact planar solution exhibits an $O(1)$ normal velocity correction. If $h_\eps/\eps \to \infty$ fails, the leading profile $V^\eps$ cannot yield a uniform approximation. For long times $t = O(\eps^{-1})$, the diffusive layer expands to $O(1)$ macroscopic width, exterior convergence to the profile $U^C$ in \eqref{UC} breaks down unless $\eps T_\eps \to 0$.
\item {Jump obstruction and exact local $L^p$ asymptotics.} Since $\rho^\eps$ is continuous, one has $\|\rho^\eps(t) - \rho^C\|_{L^\infty(\Omega)} \ge \tfrac{1}{2}|\rho_+ - \rho_-|$ on any open set intersecting both sides of the plane $\{x_1 = 0\}$. Consequently, uniform convergence to $U^C$ across $\{x_1 = 0\}$ cannot hold. The precise convergence rate is described by the local $L^p$ norm with scaling factor $\ell_\eps(t)^{-1/p}$ (Proposition~\ref{prop:sharp-Lp}).
\item {Total variation control of entropy production despite algebraic $L^2$ growth.} The framework of \cite{HLWX} imposes neither $L^1$ nor zero excess mass conditions. As a result, unweighted perturbation norms grow in rescaled time: $\|Z(\tau)\|_2 \le C B_0 (1+\tau)^{1/2+\eta}$ and $\|\nabla_y Z(\tau)\|_2 \le C B_0 (1+\tau)^\eta$, where $\eta = C_0\sqrt{\delta} < 1/8$. We bound the $L^4$ decay of $\nabla U_b^\eps$ and combine it with these estimates. The three-dimensional contribution to entropy production then has total variation $O(B_\eps \eps^{5/4-\eta})$ (Lemma~\ref{lem:perturbation}), a quantity smaller than the $O(\sqrt{\eps})$ leading conductive layer and the $O(\eps)$ correction.
\item {Extracting the order-$\eps$ initial atom without $L^1$ integrability.} Proving the identity $\mathcal{C}_b - 2J_C = -\mathcal{I}_0$ in Lemma~\ref{lem:atom-coefficient} cannot rely on $\mathcal{U}_b - \widetilde{\mathcal{U}} \in L^1(\R)$, which is unavailable. We instead appeal to the planar antiderivative hierarchy $\mathcal{Y}_y = \mathcal{U}_b - \widetilde{\mathcal{U}}$ and apply integration by parts with a smooth cutoff. This procedure isolates the initial entropy excess $-\mathcal{I}_0\Lambda_0$ as well as a nonzero dipole $-m_C\,\mathrm{d}t\otimes\delta'_{x_1=0}\otimes\mathrm{d}x_\perp$ (Proposition~\ref{prop:next}).
\end{enumerate}

\medskip
\noindent\textbf{Organization of the paper.} Section~\ref{sec:fixed} recalls the fixed dissipation stability estimates from \cite{HLWX}, derives $L^2(\R)$ bounds for $z_b = U_b - \widetilde{U}$ via the antiderivative hierarchy (Lemma~\ref{lem:background}), and displays the exact-background perturbation system. Section~\ref{sec:limit} proves Theorem~\ref{thm:main}, Proposition~\ref{prop:sharp-Lp}, and Corollary~\ref{cor:prepared}. Section~\ref{sec:entropy} establishes the $O(\sqrt{\eps})$ leading measure limit and the resolved thermal profile (Theorem~\ref{thm:leading}). It also controls the three-dimensional entropy production error in total variation (Lemma~\ref{lem:perturbation}), identifies the order-$\eps$ initial atom together with its dipole correction (Lemma~\ref{lem:atom-coefficient} and Proposition~\ref{prop:next}), and derives the weak Euler balances (Corollary~\ref{cor:flux}).

\section{The planar contact wave and perturbation estimates}\label{sec:fixed}

Throughout this section, except in the last subsection, all analysis is performed in the rescaled variables $(\tau, y)$. For planar functions, norms are taken in $y_1$ over $\R$; for three-dimensional perturbations, norms are taken in $y$ over $\R^3$. We begin by deriving planar $L^2$ and $L^\infty$ bounds for $U_b$ (Lemma~\ref{lem:background}). Then we recall the whole-space stability estimates from \cite{HLWX} (Proposition~\ref{prop:stability}) and formulate the perturbation system around $U_b^\eps$.

\begin{Lem}\label{lem:background}
For sufficiently small $\delta > 0$, the profile $\Xi$ solving \eqref{eq:profile} is positive and strictly monotone.  Moreover, for each integer $j \ge 1$,
\begin{align}\label{eq:profile-gaussian}
|\Xi(z) - \rho_\pm| \le C\delta e^{-cz^2} \quad (\pm z > 0), \qquad |\Xi^{(j)}(z)| \le C_j\delta e^{-c_j z^2},
\end{align}
where the constants $c, c_j, C, C_j$ are positive and $C_j, c_j$ depend on $j$.
The approximate wave $\widetilde{U}$ in \eqref{eq:approx} has positive temperature and satisfies the following bounds
\begin{align}\label{eq:approx-derivatives}
\begin{aligned}
|\partial_{y_1}^j(\widetilde\rho, \widetilde\theta)| \le C_j\delta(1+\tau)^{-j/2}e^{-c_j y_1^2/(1+\tau)}, \qquad j = 1, 2,\\
|\partial_{y_1}^j\widetilde u| \le C_j\delta(1+\tau)^{-(j+1)/2}e^{-c_j y_1^2/(1+\tau)}, \qquad j = 0, 1, 2
\end{aligned}
\end{align}
 In particular,
\begin{align}\label{eq:approx-leading}
\sup_{y_1 \in \R}\bigl|\widetilde{U}(\tau, y_1) - V\bigl(y_1/\sqrt{1+\tau}\bigr)\bigr| \le C\delta(1+\tau)^{-1/2}.
\end{align}
Furthermore, the one-dimensional unit dissipation NSF problem with $U_b(0) = \widetilde{U}(0)$ has a unique global strong solution $U_b = (\rho_b, u_b e_1, \theta_b)$ in a compact positive state set.  For $z_b=U_b-\widetilde U$ {and every $T_0<\infty$,}
\[
z_b \in C\bigl([0,T_0]; H^3(\R)\bigr), \qquad (u_b - \widetilde u,\, \theta_b - \widetilde\theta) \in L^2\bigl(0,T_0; H^4(\R)\bigr).
\]
Moreover,
\begin{equation}\label{eq:in-b}
\|\partial_{y_1}^j z_b(\tau)\|_\infty
\le C\sqrt{\delta}\,(1+\tau)^{-j/2 - 3/4}\sqrt{\log(2+\tau)}
\le C\sqrt{\delta}\,(1+\tau)^{-j/2 - 11/16}, \quad j = 0, 1,
\end{equation}
\begin{equation}\label{eq:in-b2}
\|z_b(\tau)\|_2 \le C\sqrt{\delta}\,(1+\tau)^{-1/2}\sqrt{\log(2+\tau)}, \quad
\|\partial_{y_1} z_b(\tau)\|_2 \le C\sqrt{\delta}\,(1+\tau)^{-1}\sqrt{\log(2+\tau)}.
\end{equation}
Consequently,
\begin{equation}\label{eq:in-grad}
\begin{aligned}
\|\partial_{y_1} U_b\|_2 &\le C\sqrt{\delta}\,(1+\tau)^{-1/4}, &
\|\partial_{y_1} U_b\|_\infty &\le C\sqrt{\delta}\,(1+\tau)^{-1/2},\\
\|\partial_{y_1} u_b\|_2 &\le C\sqrt{\delta}\,(1+\tau)^{-3/4}, &
\|\partial_{y_1} u_b\|_\infty &\le C\sqrt{\delta}\,(1+\tau)^{-1},\\
\int_0^\infty \bigl(\|\partial_{y_1}& z_b\|_2^2 + \|\partial_{y_1} u_b\|_2^2\bigr)\,\mathrm{d}\tau \le C\delta.
\end{aligned}
\end{equation}
All constants are uniform for small $\delta$ and end states in the fixed neighborhood.
\end{Lem}

\begin{proof}
\emph{Step 1.} Existence and monotonicity of $\Xi$ are given in \cite[Lemma~2.1]{HLWX}. Setting $w = \Xi'/\Xi$ and $a = \kappa/c_p$, equation \eqref{eq:profile} becomes
\begin{align}\label{eq:profile-slope}
\Xi' = \Xi w, \qquad w' = -\frac{z\Xi}{2a}w, \qquad
w(z) = w(0)\exp\left(-\frac{1}{2a}\int_0^z r\Xi(r)\,\mathrm{d}r\right).
\end{align}
We first derive the Gaussian decay bounds. The positive bounds on $\Xi$  control the exponential factor from above and below. As $\Xi'$ retains a fixed sign,
\[
|\rho_+ - \rho_-| = \int_\R |\Xi'(z)|\,\mathrm{d}z \ge c\,|w(0)|,
\]
which gives $|w(0)| \le C\delta$. We differentiate \eqref{eq:profile-slope}  repeatedly: each derivative $\Xi^{(j)}$ can be written as $w$ multiplied by a polynomial in $z$, $\Xi$, and $w$. Substituting these expressions into the tail integral, the polynomial growth is dominated by the Gaussian decay, and \eqref{eq:profile-gaussian} follows.

Next, we compute the derivatives of the approximate profile. With the scaling $z=y_1/\sqrt{1+\tau}$, the chain rule gives
\[
\partial_{y_1}^j\widetilde u
=-a(1+\tau)^{-(j+1)/2}
  \left(\frac{\Xi'}{\Xi^2}\right)^{(j)}(z),\qquad
\partial_{y_1}^j(\widetilde u^2)
=a^2(1+\tau)^{-1-j/2}
  \left(\frac{(\Xi')^2}{\Xi^4}\right)^{(j)}(z).
\]
Using also $\partial_{y_1}^j F(z)=(1+\tau)^{-j/2}F^{(j)}(z)$ for $F=\Xi,\Xi^{-1}$, we obtain \eqref{eq:approx-derivatives}. The leading temperature $p_*/(R\Xi)$ stays uniformly positive, while $\widetilde u^2/(2c_v)\le C\delta^2(1+\tau)^{-1}$. These two bounds ensure $\widetilde\theta>0$ for small $\delta$, which establishes \eqref{eq:approx-leading}.

\emph{Step 2.} We now turn to $U_b$. Its Existence, positivity, and finite-time regularity of $U_b$ are established in \cite[Proposition~2.2]{HLWX}. The estimate \eqref{eq:in-b}, including its logarithmic variant, is deduced from \cite[Corollary~2.5 and its proof]{HLWX}. For \eqref{eq:in-b2}, we use the conservative antiderivative hierarchy of \cite[(2.4)--(2.8)]{HLWX}. Let $\mathcal{U} = (\rho, \rho u, \rho(c_v\theta + u^2/2))^\top$ be the three planar conservative variables. Define $\mathcal{Y}_{y_1} = \mathcal{U}_b - \widetilde{\mathcal{U}}$ with $\mathcal{Y}(0) = 0$, and let
\[
\Gamma = \begin{pmatrix}
c_v\widetilde\theta & 0 & 0\\
-\widetilde u & 1 & 0\\
\widetilde u^2/2 - c_v\widetilde\theta & -\widetilde u & 1
\end{pmatrix}.
\]
Because the initial planar states coincide, the antiderivative is taken only for their one-dimensional difference. By \cite[Lemma~2.4, (2.22)]{HLWX},
\[
\|\partial_{y_1}^j \mathcal{V}_b(\tau)\|_2 \le C\sqrt{\delta}\,(1+\tau)^{-j/2}\sqrt{\log(2+\tau)}, \qquad 0 \le j \le 8.
\]
From Step~1, the inverse matrix $\Gamma^{-1}$ obeys
\[
\|\Gamma^{-1}\|_\infty \le C, \qquad \|\partial_{y_1}\Gamma^{-1}\|_\infty \le C\delta(1+\tau)^{-1/2}, \qquad \|\partial_{y_1}^2 \Gamma^{-1}\|_\infty \le C\delta(1+\tau)^{-1}.
\]
{Applying the product rule to $\mathcal Y=\Gamma^{-1}\mathcal V_b$, we obtain}
\begin{equation}\label{eq:antiderivative-bounds}
\begin{aligned}
\|\partial_{y_1}^j\mathcal Y\|_2
\le\sum_{i=0}^{j}\binom ji
\|\partial_{y_1}^i\Gamma^{-1}\|_\infty
\|\partial_{y_1}^{j-i}\mathcal V_b\|_2\le C\sqrt{\delta}\,(1+\tau)^{-j/2}\sqrt{\log(2+\tau)},
\ \  j=0,1,2 .
\end{aligned}
\end{equation}
{The inverse map from conservative to primitive variables has bounded first and second derivatives on the convex hull of these states, which lies in the positive density and internal-energy region. Applying the mean value formula to this map and its first derivative, we find $\|z_b\|_2 \le C\|\mathcal Y_{y_1}\|_2$ and}
\[
\begin{aligned}
\|\partial_{y_1}z_b\|_2
 &\le C\|\mathcal Y_{y_1y_1}\|_2
       +C\|\partial_{y_1}\widetilde{\mathcal U}\|_\infty
             \|\mathcal Y_{y_1}\|_2\\
 &\le C\|\mathcal Y_{y_1y_1}\|_2+
 C\delta(1+\tau)^{-1/2}\|\mathcal Y_{y_1}\|_2 .
\end{aligned}
\]
{Substituting \eqref{eq:antiderivative-bounds} proves \eqref{eq:in-b2}.}

\emph{Step 3.} Finally, \eqref{eq:approx-derivatives} implies
\[
\|\partial_{y_1}(\widetilde\rho, \widetilde\theta)\|_2 \le C\delta(1+\tau)^{-1/4}, \qquad
\|\partial_{y_1}\widetilde u\|_2 \le C\delta(1+\tau)^{-3/4}.
\]
Combining these with \eqref{eq:in-b}--\eqref{eq:in-b2} and the boundedness of $(1+\tau)^{-1/4}\sqrt{\log(2+\tau)}$ proves the time-decay bounds in \eqref{eq:in-grad}. Moreover,
\[
\|\partial_{y_1} z_b\|_2^2 + \|\partial_{y_1} u_b\|_2^2 \le C\delta(1+\tau)^{-2}\log(2+\tau) + C\delta^2(1+\tau)^{-3/2},
\]
which is integrable on $[0,\infty)$ and completes the proof of \eqref{eq:in-grad}.
\end{proof}

\begin{Rem}\label{rem:background}
The $L^2(\R)$ estimates \eqref{eq:in-b2} and the integrability of $\|\partial_{y_1} z_b\|_2^2 + \|\partial_{y_1} u_b\|_2^2$ in \eqref{eq:in-grad} are the one-dimensional bounds used in Section~\ref{sec:entropy} to prove $R_b, Q_b \in L^1((0,\infty)\times\R)$.
\end{Rem}

\begin{Prop}\cite{HLWX}\label{prop:stability}
There exist constants $\delta_*, b_* > 0$ such that, whenever $0 < \delta \le \delta_*$ and
\[
U(0, y) = U_b(0, y_1) + Z_0(y), \qquad B_0 = \|Z_0\|_{H^4(\R^3)} \le b_*,
\]
the three-dimensional NSF system with $\eps = 1$ admits a unique global strong solution $U$ whose density and temperature remain uniformly positive and bounded and whose velocity is uniformly bounded. Set $Z = U - U_b$, $\psi = Z_u$, and let $\eta, \alpha$ be as in \eqref{eq:exponents}. On every finite interval $[0, T_0]$,
\[
\begin{gathered}
Z \in C\bigl([0,T_0]; H^4(\R^3)\bigr), \qquad (Z_u, Z_\theta) \in L^2\bigl(0,T_0; H^5(\R^3)\bigr),\\
\nabla_y Z_\rho \in L^2\bigl(0,T_0; H^3(\R^3)\bigr), \qquad \partial_\tau Z \in L^2\bigl(0,T_0; H^3(\R^3)\bigr),
\end{gathered}
\]
and for all $\tau \ge 0$,
\begin{equation}\label{eq:in-Z}
\begin{aligned}
\|Z(\tau)\|_2 &\le C B_0 (1+\tau)^{1/2 + \eta},\ \
\|\psi(\tau)\|_2 + \|\nabla_y Z(\tau)\|_2 \le C B_0 (1+\tau)^\eta,\\
\|\nabla_y \psi(\tau)\|_2& + \sum_{j=2}^4 \|\nabla_y^j Z(\tau)\|_2 \le C B_0 (1+\tau)^{-1/2 + \eta},\ \ \ 
\|Z(\tau)\|_\infty \le C B_0 (1+\tau)^{-\alpha},\\
\|\psi(\tau)\|_\infty& + \|\nabla_y Z(\tau)\|_\infty + \|\nabla_y^2 Z(\tau)\|_\infty \le C B_0 (1+\tau)^{-1/2 + \eta}.
\end{aligned}
\end{equation}
The constants and thresholds are uniform for end states in the fixed neighborhood and $0 < \delta \le \delta_*$. No $L^1$ integrability, spatial moment, or zero-integral condition is assumed.
\end{Prop}

\begin{proof}
Global existence, regularity, positivity, and the last two lines of \eqref{eq:in-Z} are \cite[Theorem~1.1]{HLWX}, with initial perturbation norm denoted by $B_0$. The three estimates in the $L^2$ norm of \eqref{eq:in-Z} follow from \cite[(6.3)--(6.4)]{HLWX}, which follow from the fourth-order weighted energy estimate (6.2), its equivalence with (4.6), and the lower bound $\omega \ge (1+\tau)^{-1}$ on the entropy weight in \cite{HLWX}. In particular, $\|Z(\tau)\|_2$ is allowed to grow at rate $(1+\tau)^{1/2+\eta}$.

By homogeneous interpolation of \eqref{eq:in-Z},
\[
\|\psi\|_3 + \|\nabla_y Z\|_3 \le C B_0 (1+\tau)^{-1/4+\eta}, \qquad
\|\nabla_y^2 Z\|_3 \le C B_0 (1+\tau)^{-1/2+\eta},
\]
so the quadratic continuation product satisfies
\[
(1+\tau)^{1/2}\|\psi\|_\infty \|\nabla_y Z\|_3 \le C B_0^2 (1+\tau)^{-1/4 + 2\eta},
\]
where $-1/4+\eta < 0$ and $-1/4+2\eta < 0$ since $\eta < 1/8$. The remaining continuation bounds and the choice of $b_*$ are proved in \cite[Section~6.3]{HLWX}.
\end{proof}

 Now we subtract the exact planar contact wave from the solution to obtain the perturbation. Set $$U_b^\eps(t, x_1) = U_b(t/\eps, x_1/\eps),\ \ (\phi, \psi, \zeta) = U^\eps - U_b^\eps.$$ Suppressing the superscript $\eps$ on $U^\eps$ and $U_b^\eps$, write 
\begin{align}\label{Dp}
U_b = (\rho_b, u_b e_1, \theta_b),\ \  p_b = R\rho_b\theta_b,\ \ D = \partial_t + u\cdot\nabla, \ \ D_1 = \partial_t + u_b\partial_1.
\end{align}
 Subtracting the exact planar NSF system from \eqref{eq:nsf} gives
\begin{equation}\label{eq:subtraction}
\begin{cases}
D\phi + \rho\diver\psi = -\psi_1 \partial_1 \rho_b - \phi\partial_1 u_b,\\
\rho D\psi + \nabla(p - p_b) - \eps\diver S(\psi) = -\bigl(\rho\psi_1\partial_1 u_b + \phi D_1 u_b\bigr)e_1,\\
c_v\rho D\zeta + p\diver\psi - \eps\kappa\Delta\zeta = -(p - p_b)\partial_1 u_b - c_v\rho\psi_1\partial_1\theta_b - c_v\phi D_1\theta_b\\
\qquad\qquad\qquad\qquad\qquad\qquad\qquad+ \eps\Bigl[Q(\psi) + \bigl(4\mu\partial_1\psi_1 + 2\lambda\diver\psi\bigr)\partial_1 u_b\Bigr],
\end{cases}
\end{equation}
since $D f = D_1 f + \psi_1\partial_1 f$ for any planar function $f$ and $$Q(u) - \nu|\partial_1 u_b|^2 = Q(\psi) + (4\mu\partial_1\psi_1 + 2\lambda\diver\psi)\partial_1 u_b.$$ {Every term on the right-hand side of \eqref{eq:subtraction} contains at least one factor of $(\phi,\psi,\zeta)$.} Subtracting the approximate profile \eqref{eq:approx} directly would leave nonzero planar residuals with infinite $L^2(\R^3)$ norm.

\section{The vanishing dissipation limit}\label{sec:limit}
In this section we accomplish four tasks. First, we rescale Proposition~\ref{prop:stability} back to physical variables. Second, we prove Theorem~\ref{thm:main}, including the $O(\delta)$ jump obstruction across $\{x_1 = 0\}$. Third, we establish the sharp local $L^p$ asymptotics on expanding intervals $[h, T_\eps]$ (Proposition~\ref{prop:sharp-Lp}). Finally, we prepare the time-shifted initial data (Corollary~\ref{cor:prepared}).

We carry out the rescaling as follows. For an initial family satisfying \eqref{eq:data}, set $g_0^\eps(y) = f_0^\eps(\eps y)$. A direct calculation gives
\[
\|g_0^\eps\|_{H^4(\R^3)}^2 = \sum_{|\beta| \le 4} \eps^{2|\beta| - 3}\|\partial_x^\beta f_0^\eps\|_2^2,
\]
which equals $B_\eps^2$ by definition of $B_\eps$. Applying Proposition~\ref{prop:stability} with initial data $\widetilde{U}(0, y_1) + g_0^\eps(y)$, we obtain a unique global strong solution $U(\tau, y)$ of the unit-dissipation NSF system. Define
\[
U^\eps(t,x) = U(t/\eps, x/\eps)=U(\tau, y).
\]
Each first derivative yields a factor $\eps^{-1}$, while each second-order dissipative term yields $\eps\,\eps^{-2} = \eps^{-1}$, so $U^\eps$ solves \eqref{eq:nsf}. For each fixed $\eps > 0$, the rescaling is invertible and maintains the strong regularity class on every finite interval $[0,T]$. Writing $Z^\eps = U^\eps - U_b^\eps$, we have
\[
\begin{gathered}
Z^\eps \in C\bigl([0,T]; H^4(\R^3)\bigr), \qquad (Z_u^\eps, Z_\theta^\eps) \in L^2\bigl(0,T; H^5(\R^3)\bigr),\\
\nabla Z_\rho^\eps \in L^2\bigl(0,T; H^3(\R^3)\bigr), \qquad \partial_t Z^\eps \in L^2\bigl(0,T; H^3(\R^3)\bigr).
\end{gathered}
\]
Uniqueness and the uniform positive state bounds follow from Proposition~\ref{prop:stability}.

With $\tau = t/\eps$ and $Z = U - U_b$, the norm scaling identities are
\[
\|\partial_x^\beta Z^\eps(t)\|_2 = \eps^{3/2 - |\beta|}\|\partial_y^\beta Z(\tau)\|_2, \qquad
\|Z^\eps(t)\|_\infty = \|Z(\tau)\|_\infty.
\]
In particular, \eqref{eq:in-Z} gives
\begin{equation}\label{eq:lim-perturbation}
\|Z^\eps(t)\|_2 \le C B_\eps \eps^{3/2}(1+t/\eps)^{1/2+\eta}, \qquad
\|Z^\eps(t)\|_\infty \le C B_\eps (1+t/\eps)^{-\alpha}, \qquad \alpha = \frac{1}{4} - \eta,
\end{equation}
where the $L^2$ norm is over $\R^3$.

{To identify the initial trace, enclose a bounded measurable} $\Omega\subset\R^3$ {in a cylinder $(-L,L)\times K$,} $|K|<\infty${. For} $1\le p<\infty${, $c>0$ and $s>0$, the change of variables $z=x_1/s$ gives}
\begin{equation}\label{eq:lim-gaussian}
\|e^{-c x_1^2/s^2}\|_{L^p(\R\times K)}
=\left(|K|s\int_\R e^{-cpz^2}\,\mathrm{d}z\right)^{1/p}.
\end{equation}
{At $\tau=0$, \eqref{eq:approx} and \eqref{eq:profile-gaussian} give $|\widetilde U(0,y_1)-U^C(y_1)|\le C\delta e^{-c y_1^2}$ for $y_1\ne0$. For the initial perturbation,} $\|f_0^\eps\|_2\le B_\eps\eps^{3/2}$ {and $\|f_0^\eps\|_\infty=\|g_0^\eps\|_\infty\le C B_\eps$. Hence}
\[
\|f_0^\eps\|_{L^p(\Omega)}\le
\begin{cases}
|\Omega|^{1/p-1/2}\|f_0^\eps\|_2,&1\le p\le2,\\
\|f_0^\eps\|_2^{2/p}\|f_0^\eps\|_\infty^{1-2/p},&2\le p<\infty.
\end{cases}
\]
{Using \eqref{eq:lim-gaussian} with $s=\eps$ in \eqref{eq:data} gives}
\begin{equation}\label{eq:lim-initial-trace}
\|U_0^\eps-U^C\|_{L^p(\Omega)}
\le C_{\Omega,p}\left(\delta\eps^{1/p}
+B_\eps\eps^{\min\{3/2,3/p\}}\right)\longrightarrow0.
\end{equation}

\subsection{Uniform approximation and convergence away from the contact plane}\indent
\begin{proof}[The proof of Theorem~\ref{thm:main}] The proof of this theorem is divided into the following two steps. 
\emph{Step 1.} In physical variables, the rescaled approximate wave $\widetilde{U}^\eps(t,x_1) = \widetilde{U}(t/\eps, x_1/\eps)$ is
\begin{equation}\label{eq:lim-explicit-profile}
\begin{aligned}
\widetilde\rho^\eps &= \Xi(z), &
\widetilde u^\eps &= -a(1+t/\eps)^{-1/2}\frac{\Xi'(z)}{\Xi(z)^2}, &
\widetilde\theta^\eps &= \frac{p_*}{R\Xi(z)} - \frac{|\widetilde u^\eps|^2}{2c_v},\\
z &= \frac{x_1}{\ell_\eps(t)}, &
\ell_\eps(t) &= \eps\sqrt{1+t/\eps} = \sqrt{\eps(t+\eps)}.
\end{aligned}
\end{equation}
Hence $$\|\widetilde{U}^\eps(t) - V^\eps(t)\|_\infty \le C\delta(1+t/\eps)^{-1/2}.$$ Writing
\begin{equation}\label{eq:lim-three-errors}
U^\eps - V^\eps = Z^\eps + (U_b^\eps - \widetilde{U}^\eps) + (\widetilde{U}^\eps - V^\eps),
\end{equation}
and combining \eqref{eq:in-b}, \eqref{eq:lim-perturbation}, and \eqref{eq:lim-explicit-profile}, we obtain \eqref{eq:inner} for all $t \ge 0$. 
Since all three exponents are negative, $h_\eps/\eps \to \infty$ implies $$\sup_{t \ge h_\eps}\|U^\eps(t) - V^\eps(t)\|_\infty \to 0,$$ proving sufficiency in \eqref{eq:inneriff}. Because $x_1 \mapsto x_1/\ell_\eps(t)$ is bijective for each $t$, this is equivalent to uniform convergence of $U^\eps(t, \ell_\eps(t)z, x_\perp)$ to $V(z)$ over $(z, x_\perp) \in \R\times\R^2$.

To prove necessity in \eqref{eq:inneriff}, fix any $\tau \ge 0$. Since $Z(\tau) \in H^4(\R^3) \subset C_0(\R^3)$ (by uniform continuity and $L^2$ integrability), fixing $y_1$ and letting $|y_\perp| \to \infty$ gives, for each fixed $\eps$,
\begin{equation}\label{eq:lim-transverse-lower}
\|U^\eps(\eps\tau) - V^\eps(\eps\tau)\|_\infty \ge \sup_{y_1 \in \R}\bigl|U_b(\tau, y_1) - V\bigl(y_1/\sqrt{1+\tau}\bigr)\bigr|.
\end{equation}
For every finite $\tau_0 > 0$, the right-hand side of \eqref{eq:lim-transverse-lower} is positive at some $\tau_* > \tau_0$. Otherwise, $U_b(\tau, y_1)$ would equal $V(y_1/\sqrt{1+\tau})$ for all $\tau > \tau_0$; its velocity would vanish, and the planar continuity equation would require
\[
0 = \partial_\tau \Xi\!\left(\frac{y_1}{\sqrt{1+\tau}}\right) = -\frac{z\,\Xi'(z)}{2(1+\tau)},
\]
contradicting the strict monotonicity of $\Xi$. If $h_\eps/\eps$ fails to tend to $\infty$, choose a subsequence on which $h_\eps/\eps \le \tau_0 < \infty$. At $\tau_* > \tau_0$ chosen as above, $\eps\tau_* \ge h_\eps$ along the subsequence, and \eqref{eq:lim-transverse-lower} yields an $\eps$-independent positive lower bound. This proves \eqref{eq:inneriff}.

\emph{Step 2.}
{For $x_1\ne0$, \eqref{eq:profile-gaussian} gives $|V^\eps(t,x_1)-U^C(x_1)|\le C\delta e^{-c x_1^2/\ell_\eps(t)^2}$. By \eqref{eq:lim-three-errors}, the pointwise Gaussian in \eqref{eq:lim-explicit-profile}, and \eqref{eq:in-b}, \eqref{eq:lim-perturbation}, it follows that}
\begin{equation}\label{eq:lim-step-error}
|U^\eps(t,x) - U^C(x_1)| \le C B_\eps (1+t/\eps)^{-\alpha} + C\sqrt{\delta}\,(1+t/\eps)^{-11/16} + C\delta\exp\!\left(-\frac{c x_1^2}{\ell_\eps(t)^2}\right).
\end{equation}
To prove \eqref{eq:outeriff}, define for $q \ge 0$
\[
F(q) = \max\bigl\{|\Xi(q) - \rho_+|,\, |\Xi(-q) - \rho_-|\bigr\}.
\]
Strict monotonicity of $\Xi$ implies that $F$ is continuous and strictly decreasing on $[0,\infty)$, with $F(q) > 0$ for finite $q$, $F(q) \to 0$ as $q \to \infty$, and $F(0) \ge |\rho_+ - \rho_-|/2$. Since there is no velocity correction in the density component of $\widetilde{U}^\eps$, for any fixed $d > 0$ and $h_\eps \le T_\eps < \infty$,
\begin{equation}\label{eq:lim-exact-window}
\begin{aligned}
&\left|\sup_{\substack{h_\eps \le t \le T_\eps,\, |x_1| \ge d\\ x_\perp \in \R^2}} |\rho^\eps - \rho^C| - F\!\left(\frac{d}{\sqrt{\eps(T_\eps + \eps)}}\right)\right|
\\
\le &C B_\eps (1 + h_\eps/\eps)^{-\alpha}+ C\sqrt{\delta}\,(1 + h_\eps/\eps)^{-11/16}.
\end{aligned}
\end{equation}
Indeed, $|\rho^\eps - \Xi(x_1/\ell_\eps(t))|$ is bounded by the right-hand side of \eqref{eq:lim-exact-window}, while the exterior supremum of $|\Xi(x_1/\ell_\eps(t)) - \rho^C(x_1)|$ equals $F(d/\ell_\eps(T_\eps))$ because $\ell_\eps(t)$ increases in $t$ and each one-sided tail decreases with $|x_1|$.

Under $h_\eps/\eps \to \infty$, \eqref{eq:lim-exact-window} shows that the exterior density error vanishes if and only if $\eps T_\eps \to 0$, and \eqref{eq:lim-step-error} then gives sufficiency for $U^\eps$, proving \eqref{eq:outeriff}. At the critical and supercritical scales, \eqref{eq:lim-exact-window} gives
\[
\lim_{\eps\to0}\,
\sup_{\substack{h_\eps\le t\le T_\eps,\ |x_1|\ge d\\x_\perp\in\R^2}}
 |\rho^\eps-\rho^C|=
\begin{cases}
F(d/\sqrt{q}), & \eps T_\eps \to q \in (0,\infty),\\
F(0), & \eps T_\eps \to \infty,
\end{cases}
\]
and for $T_\eps = \infty$, take the supremum over finite terminal
times.

On a moving exterior region $\{t \ge h_\eps,\, |x_1| \ge N_\eps\ell_\eps(t)\}$ with $N_\eps \to \infty$, \eqref{eq:lim-step-error} gives
\[
\sup_{\substack{t \ge h_\eps,\, |x_1| \ge N_\eps\ell_\eps(t)\\ x_\perp \in \R^2}} |U^\eps - U^C|
\le C B_\eps (1 + h_\eps/\eps)^{-\alpha} + C\sqrt{\delta}\,(1 + h_\eps/\eps)^{-11/16} + C\delta e^{-c N_\eps^2} \longrightarrow 0,
\]
completing the proof of Theorem~\ref{thm:main}. If the excluded band $|x_1| < N_\eps\ell_\eps(t)$ is also required to shrink at each fixed positive time, it suffices to choose $N_\eps \to \infty$ with $N_\eps\sqrt{\eps} \to 0$ (such as $N_\eps = \sqrt{|\log\eps|}$).

\end{proof}

\subsection{Sharp local \texorpdfstring{$L^p$}{Lp} asymptotics} 

On any open set $\Omega \subset \R^3$ meeting $\{x_1 = 0\}$ from both sides, continuity of $\rho^\eps(t, x)$ yields
\begin{equation}\label{eq:lim-jump-obstruction}
\|\rho^\eps(t) - \rho^C\|_{L^\infty(\Omega)}\ge\max_{\pm}|\rho^\eps(t,x^0)-\rho_\pm| \ge \frac{1}{2}|\rho_+ - \rho_-|,\ \ \ x^0\in\Omega\cap\{x_1=0\}, 
\end{equation}
because the two one-sided limits of $\rho^\eps$ agree at $\{x_1 = 0\}$. Hence \eqref{eq:inner} cannot be upgraded to uniform convergence to $U^C$ across the contact plane.

\begin{Prop}\label{prop:sharp-Lp}
Fix $h, L > 0$, let $K \subset \R^2$ be bounded and measurable with $0 < |K| < \infty$, and let $1 \le p < \infty$. Set
\[
A_p = \left(\int_\R |V(z) - U^C(z)|^p\,\mathrm{d}z\right)^{1/p} > 0.
\]
If $T_\eps \ge h$ satisfies $\eps T_\eps \to 0$, then
\begin{equation}\label{eq:lim-relative-Lp}
\sup_{h \le t \le T_\eps} \left|\ell_\eps(t)^{-1/p}\|U^\eps(t) - U^C\|_{L^p((-L,L)\times K)} - |K|^{1/p} A_p\right| \longrightarrow 0.
\end{equation}
In particular, for every fixed $0 < h < T < \infty$,
\begin{equation}\label{eq:lim-fixed-Lp}
\sup_{h \le t \le T} \left|\eps^{-1/(2p)}\|U^\eps(t) - U^C\|_{L^p((-L,L)\times K)} - |K|^{1/p} t^{1/(2p)} A_p\right| \longrightarrow 0.
\end{equation}
Consequently, on every bounded measurable $\Omega=(-L,L)\times K$, $\sup_{h \le t \le T}\|U^\eps(t) - U^C\|_{L^p(\Omega)} \le C_{h,T,\Omega,p}\eps^{1/(2p)}$.
\end{Prop}

\begin{proof}
\emph{Step 1.} Gaussian decay and the nonzero jump give $0 < A_p < \infty$. For $V^\eps$, setting $x_1 = \ell_\eps(t)z$ yields
\[
\ell_\eps(t)^{-1}\|V^\eps(t) - U^C\|_{L^p((-L,L)\times K)}^p = |K|\int_{-L/\ell_\eps(t)}^{L/\ell_\eps(t)} |V(z) - U^C(z)|^p\,\mathrm{d}z.
\]
Since $\ell_\eps(T_\eps) = \sqrt{\eps(T_\eps + \eps)} \to 0$, the right-hand side tends uniformly on $[h, T_\eps]$ to $|K| A_p^p$. We now estimate the remaining three terms in \eqref{eq:lim-three-errors} after dividing by $\ell_\eps(t)^{1/p} = \eps^{1/p}(1+t/\eps)^{1/(2p)}$.

\emph{Step 2.} Since $\eps T_\eps\to0$, for sufficiently small $\eps$ we have $h/\eps\le1+t/\eps\le2\eps^{-2}$ throughout $[h,T_\eps]$. If $1\le p\le2$, then $1/2+\eta-1/(2p)\ge0$. Local H\"older's inequality and \eqref{eq:lim-perturbation} give
\[
\begin{aligned}
\frac{\|Z^\eps(t)\|_{L^p(\Omega)}}{\ell_\eps(t)^{1/p}}
&\le\frac{|\Omega|^{1/p-1/2}\|Z^\eps(t)\|_2}{\ell_\eps(t)^{1/p}}
\le C_{L,K,p}B_\eps\eps^{3/2-1/p}(1+t/\eps)^{1/2+\eta-1/(2p)}\\
&\le C_{L,K,p}B_\eps\eps^{3/2-1/p-2(1/2+\eta-1/(2p))}
=C_{L,K,p}B_\eps\eps^{1/2-2\eta}.
\end{aligned}
\]
{If} $2\le p<\infty${, interpolation in \eqref{eq:lim-perturbation} gives $$\|Z^\eps(t)\|_p\le\|Z^\eps(t)\|_2^{2/p}\|Z^\eps(t)\|_\infty^{1-2/p}\le CB_\eps\eps^{3/p}(1+t/\eps)^{-\alpha+3/(2p)}.$$ Using the lower or upper bound on $1+t/\eps$ according to the sign of $1/p-\alpha$, we obtain}
\[
\begin{aligned}
\frac{\|Z^\eps(t)\|_p}{\ell_\eps(t)^{1/p}}
&\le CB_\eps\eps^{2/p}(1+t/\eps)^{1/p-\alpha}\le C_{h,p} B_\eps
\begin{cases}
\eps^{\alpha+1/p},&1/p\le\alpha,\\
\eps^{2\alpha},&1/p>\alpha.
\end{cases}
\end{aligned}
\]
{By \eqref{eq:exponents}, $1/2-2\eta=2\alpha>0$, so all three powers are positive.}

\emph{Step 3.} For $U_b^\eps - \widetilde{U}^\eps$, estimate \eqref{eq:in-b} gives
\[
\frac{\|U_b^\eps - \widetilde{U}^\eps\|_{L^p((-L,L)\times K)}}{\ell_\eps(t)^{1/p}}
\le C_{L,K,p}\sqrt{\delta}\,\eps^{-1/p}(1+t/\eps)^{-11/16 - 1/(2p)}
\le C\sqrt{\delta}\,\eps^{11/16 - 1/(2p)} \longrightarrow 0.
\]
Finally, \eqref{eq:lim-explicit-profile} and Gaussian decay yield
\[
\frac{\|\widetilde{U}^\eps(t) - V^\eps(t)\|_{L^p((-L,L)\times K)}}{\ell_\eps(t)^{1/p}}
\le C_{K,p}\delta\bigl((1+t/\eps)^{-1/2} + (1+t/\eps)^{-1}\bigr)
\le C_{h,K,p}\delta\sqrt{\eps}.
\]
Applying the reverse triangle inequality in $L^p$ to \eqref{eq:lim-three-errors} proves \eqref{eq:lim-relative-Lp}. On $[h, T]$, multiplying by $(t+\eps)^{1/(2p)} \to t^{1/(2p)}$ proves \eqref{eq:lim-fixed-Lp}, and enclosing any bounded $\Omega$ in a cylinder yields the final assertion.
\end{proof}

\begin{Rem}\label{rem:sharp-Lp}
Proposition~\ref{prop:sharp-Lp} shows that $\eps^{1/(2p)}$ is the exact asymptotic rate of $\|U^\eps(t) - U^C\|_{L^p(\Omega)}$, with leading coefficient $|K|^{1/p} t^{1/(2p)} A_p$, valid uniformly up to any expanding time $T_\eps = o(\eps^{-1})$.
\end{Rem}

\begin{Cor}[Time-shifted initial data]\label{cor:prepared}
Let $t_\eps > 0$ satisfy $t_\eps \to 0$ and $t_\eps/\eps \to \infty$. Set $\widehat{U}_0^\eps(x) = U^\eps(t_\eps, x)$ and
\[
\widehat{U}^\eps(t,x) = U^\eps(t + t_\eps, x), \qquad
\widehat{V}^\eps(t,x) = V\bigl(x_1/\widehat\ell_\eps(t)\bigr), \qquad
\widehat\ell_\eps(t) = \ell_\eps(t + t_\eps).
\]
Then $\widehat{U}^\eps$ is the unique global strong solution with initial state $\widehat{U}_0^\eps$, within the same regularity class relative to the shifted background $U_b^\eps(\cdot+ t_\eps)$. Moreover,
\begin{equation}\label{eq:lim-prepared-uniform}
\begin{aligned}
\sup_{t \ge 0} \|\widehat{U}^\eps(t) - \widehat{V}^\eps(t)\|_\infty
\le C B_\eps (1 + t_\eps/\eps)^{-\alpha} + C\sqrt{\delta}\,(1 + t_\eps/\eps)^{-11/16} + C\delta(1 + t_\eps/\eps)^{-1/2} \longrightarrow 0
\end{aligned}
\end{equation}
as $\eps \to 0$ (with $B_\eps \to 0$). 
For every bounded domain $\Omega \subset \R^3$ and $1 \le p < \infty$, 
\[
\widehat{U}_0^\eps \longrightarrow U^C \quad\text{in } L^p(\Omega), \qquad
\sup_{0 \le t \le T}\|\widehat{U}^\eps(t) - U^C\|_{L^p(\Omega)} \longrightarrow 0
\]
for each fixed $T < \infty$. Furthermore, for fixed $d > 0$, exterior convergence on $[0, T_\eps]$ holds precisely when $\eps T_\eps \to 0$, and Proposition~\ref{prop:sharp-Lp} remains valid on $[h, T_\eps]$ with $\widehat{U}^\eps$ and $\widehat\ell_\eps$ in place of $U^\eps$ and $\ell_\eps$.
\end{Cor}

\begin{proof}
Since \eqref{eq:nsf} is autonomous, translating a solution in time preserves both the solution and its regularity. Uniqueness follows  by gluing any competing solution to $U^\eps$ on the interval $[0, t_\eps]$;  the $H^4$ traces agree at $t_\eps$, which keeps the solution within the same uniqueness class. Evaluating \eqref{eq:inner} at $t + t_\eps$ and taking the supremum over $t \ge 0$ gives \eqref{eq:lim-prepared-uniform}.

Enclosing $\Omega$ in a bounded cylinder, the Gaussian tails of $V$ give
\[
\|\widehat{V}^\eps(0) - U^C\|_{L^p(\Omega)} \le C_{\Omega,p}\delta\bigl[\eps(t_\eps + \eps)\bigr]^{1/(2p)}, \qquad
\sup_{0 \le t \le T}\|\widehat{V}^\eps(t) - U^C\|_{L^p(\Omega)} \le C_{T,\Omega,p}\delta\eps^{1/(2p)},
\]
for small $\eps$. Adding $|\Omega|^{1/p}$ times the right-hand side of \eqref{eq:lim-prepared-uniform}, we establish both $L^p(\Omega)$ convergences. Choosing $t_\eps = \sqrt{\eps}$, \eqref{eq:lim-prepared-uniform} becomes
\[
C\bigl(B_\eps \eps^{\alpha/2} + \sqrt{\delta}\,\eps^{11/32} + \delta\eps^{1/4}\bigr),
\]
and the initial local $L^p$ error adds $C_{\Omega,p}\delta\eps^{3/(4p)}$.

To recover the profile term, we applying \eqref{eq:lim-exact-window} on $[t_\eps, T_\eps + t_\eps]$, obtaining $F(d/\sqrt{\eps(T_\eps + t_\eps + \eps)})$. This vanishes as $\eps \rightarrow 0$ exactly when $\eps T_\eps \to 0$. Finally, applying Proposition~\ref{prop:sharp-Lp} on $[h, T_\eps + t_\eps]$ and noting that $t + t_\eps + \eps \to t$ uniformly on $[h, T]$, we deduce the local $L^p$ asymptotics.
\end{proof}

\begin{Rem}\label{rem:unshifted-velocity}
At $t = 0$, even when $f_0^\eps = 0$, the unshifted data \eqref{eq:data} satisfy
\[
\|U_0^\eps - V^\eps(0)\|_\infty \ge a\left\|\frac{\Xi'}{\Xi^2}\right\|_\infty > 0.
\]
A short evolution of duration $t_\eps \to 0$ with $t_\eps/\eps \to \infty$ dissipates this initial normal velocity mismatch at leading order. Consequently, the uniform layer approximation \eqref{eq:lim-prepared-uniform} holds from $t = 0$. Nevertheless, \eqref{eq:lim-jump-obstruction} still rules out uniform convergence to $U^C$ across $\{x_1 = 0\}$.
\end{Rem}

\section{Entropy production and the Euler balances}\label{sec:entropy}

In this section we derive the two-term asymptotic expansion of $\Sigma^\eps$ and establish the weak Euler balances. We first establish the  leading singular measure $\sqrt{\eps}\Lambda_C$ and resolved thermal profile $G^\eps$ (Theorem~\ref{thm:leading}). Our tools here are the total variation bound for the three-dimensional error (Lemma~\ref{lem:perturbation}) and the spacetime integrability of the planar remainders (Lemma~\ref{lem:planar-remainder}). We then compute the exact initial atom coefficient $\mathcal{C}_b - 2J_C = -\mathcal{I}_0$ via the antiderivative hierarchy (Lemma~\ref{lem:atom-coefficient}), derive the order-$\eps$ distributional correction together with the leading $O(\eps)$ viscous initial atom (Proposition~\ref{prop:next}), and finally verify the weak Euler balances (Corollary~\ref{cor:flux}).

\subsection{Estimates for the entropy production} 
Set
\begin{align}\label{eq:ent-contact-density}
H(z) = \left(\frac{\Xi'(z)}{\Xi(z)}\right)^2, \qquad
J_C = \kappa\int_\R H(z)\,\mathrm{d}z, \qquad
\Lambda_C = J_C t^{-1/2}\,\mathrm{d}t\otimes\delta_{x_1=0}\otimes\mathrm{d}x_\perp.
\end{align}
By Lemma~\ref{lem:background}, $H$ has Gaussian decay and all its moments are finite. For the unshifted family $U^\eps$, define the nonnegative total and viscous entropy production measures
\begin{align}\label{eq:entropy-measures}
\mathrm{d}\Sigma^\eps = \eps\left\{\frac{Q(u^\eps)}{\theta^\eps} + \kappa\frac{|\nabla\theta^\eps|^2}{(\theta^\eps)^2}\right\}\mathrm{d}t\,\mathrm{d}x, \qquad
\mathrm{d}\Sigma_v^\eps = \eps\frac{Q(u^\eps)}{\theta^\eps}\,\mathrm{d}t\,\mathrm{d}x,
\end{align}
extended to $[0,\infty)\times\R^3$ by giving $\{t = 0\}$ zero mass for each fixed $\eps$. To retain the smooth diffusive layer at width $\ell_\eps(t) = \sqrt{\eps(t+\eps)}$, define
\begin{equation}\label{eq:ent-smooth}
\mathrm{d}\widetilde{\Sigma}^\eps = \frac{\kappa}{t+\eps}\,H\!\left(\frac{x_1}{\ell_\eps(t)}\right)\mathrm{d}t\,\mathrm{d}x.
\end{equation}

Estimate \eqref{eq:ent-smooth-tv} also resolves the normal structure of the conductive dissipation. Setting $$G^\eps(t, z, x_\perp) = \ell_\eps(t)\nabla_x\log\theta^\eps(t, \ell_\eps(t)z, x_\perp),$$ we obtain on $[0,T]\times\R_z\times K$
\begin{equation}\label{eq:ent-resolved}
\left\|\frac{\kappa|G^\eps|^2}{\sqrt{t+\eps}} - \frac{\kappa H(z)}{\sqrt{t}}\right\|_{L^1([0,T]\times\R_z\times K)} \le C_{T,K}\sqrt{\eps}.
\end{equation}

In planar unit dissipation expressions, write $y$ for the normal coordinate and define
\[
D_b(\tau, y) = \nu\frac{(\partial_y u_b)^2}{\theta_b} + \kappa\frac{(\partial_y \theta_b)^2}{\theta_b^2}, \qquad
D_c(\tau, y) = \frac{\kappa}{1+\tau}\,H\!\left(\frac{y}{\sqrt{1+\tau}}\right).
\]
The exact planar background production measure is $\mathrm{d}\Sigma_b^\eps = \eps^{-1} D_b(t/\eps, x_1/\eps)\,\mathrm{d}t\,\mathrm{d}x$.

\begin{Lem}\label{lem:perturbation}
Let $T > 0$ and $K \subset \R^2$ be a bounded measurable set. Then
\begin{equation}\label{eq:ent-perturbation-tv}
\eps^{-1}\bigl|\Sigma^\eps - \Sigma_b^\eps\bigr|\bigl([0,T]\times\R\times K\bigr)
\le C_{T,K}\bigl(B_\eps \eps^{1/4-\eta} + B_\eps^2 \eps^{1-2\eta}\bigr).
\end{equation}
The same bound holds separately for the viscous and thermal dissipation terms.
\end{Lem}

\begin{proof}
Write $\Omega_K = \R\times K$. From \eqref{eq:in-grad} and \eqref{eq:in-Z}, we obtain 
\begin{align}\label{Ze}
\begin{aligned}
\|Z^\eps(t)\|_2 &\le C B_\eps \eps^{3/2}(1+t/\eps)^{1/2+\eta}, &
\|\nabla Z^\eps(t)\|_2 &\le C B_\eps \eps^{1/2}(1+t/\eps)^\eta,\\
\|\nabla U_b^\eps(t)\|_{L^2(\Omega_K)} &\le C_K \eps^{-1/2}(1+t/\eps)^{-1/4}, &
\|\nabla U_b^\eps(t)\|_\infty &\le C\eps^{-1}(1+t/\eps)^{-1/2}.
\end{aligned}
\end{align}
Interpolating between the $L^2$ and $L^\infty$ bounds for $\nabla U_b^\eps$, we obtain
\begin{align}\label{L4}
\|\nabla U_b^\eps(t)\|_{L^4(\Omega_K)}^2 \le C_K \eps^{-3/2}(1+t/\eps)^{-3/4}.
\end{align}
 Let $\sigma^\eps$ and $\sigma_b^\eps$ denote the densities of $\eps^{-1}\Sigma^\eps$ and $\eps^{-1}\Sigma_b^\eps$. The uniform lower bounds $\rho \ge c > 0$, $\theta \ge c > 0$ and the quadratic structure of the entropy production yield
\[
|\sigma^\eps - \sigma_b^\eps| \le C\Bigl(|\nabla Z^\eps|\,|\nabla U_b^\eps| + |\nabla Z^\eps|^2 + |Z^\eps|\,|\nabla U_b^\eps|^2\Bigr).
\]
H\"older's inequality over $\Omega_K$ yields
\[
\|\sigma^\eps - \sigma_b^\eps\|_{L^1(\Omega_K)} \le C_K\Bigl(B_\eps (1+t/\eps)^{-1/4+\eta} + B_\eps^2 \eps(1+t/\eps)^{2\eta}\Bigr).
\]
Integrating over $[0,T]$ and using
\[
\int_0^T (1+t/\eps)^{-1/4+\eta}\,\mathrm{d}t \le C_T \eps^{1/4-\eta}, \qquad
\eps\int_0^T (1+t/\eps)^{2\eta}\,\mathrm{d}t \le C_T \eps^{1-2\eta}
\]
proves \eqref{eq:ent-perturbation-tv}. Since the viscous and thermal terms have the same quadratic structure, the same argument applies to each separately.
\end{proof}

\begin{Rem}\label{rem:perturbation-eta}
The bound on $\|Z^\eps\|_2$ in \eqref{Ze}, combined with the $L^4$ estimate \eqref{L4}, leads to the decay exponent $-1/4+\eta$ for the cross term $\|\nabla Z^\eps\|_2 \|\nabla U_b^\eps\|_{L^2}$. This exponent coincides with the one obtained from the $Z^\eps$ contribution. Because $\eta < 1/8$, the resulting error $O(B_\eps \eps^{1/4-\eta})$ vanishes in $\eps^{-1}\Sigma^\eps$, which allows us to isolate the order-$\eps$ distributional limit in Proposition \ref{prop:next}.
\end{Rem}

\begin{Lem}\label{lem:planar-remainder}
The planar entropy production defect $R_b = D_b - D_c$ and the planar viscous production density $Q_b = \nu(\partial_y u_b)^2/\theta_b$ both belong to $L^1((0,\infty)\times\R)$.
\end{Lem}

\begin{proof}
Recall that $z_b = U_b - \widetilde{U}$. Let $\widetilde{D}$ denote the planar entropy production density evaluated at $\widetilde{U}$. Positivity and expansion of the squares give
\begin{align*}
\|D_b(\tau) - \widetilde{D}(\tau)\|_{L^1(\R)}
&\le C\Bigl(\|\partial_y z_b\|_2 \|\partial_y \widetilde{U}\|_2 + \|\partial_y z_b\|_2^2 + \|z_b\|_\infty \|\partial_y \widetilde{U}\|_2^2\Bigr)\\
&\le C\Bigl((1+\tau)^{-5/4}\sqrt{\log(2+\tau)} + (1+\tau)^{-2}\log(2+\tau) + (1+\tau)^{-19/16}\Bigr).
\end{align*}
Here the Gaussian estimate \eqref{eq:approx-derivatives} gives $\|\partial_y\widetilde U\|_2\le C(1+\tau)^{-1/4}$, and \eqref{eq:in-b}--\eqref{eq:in-b2} bound the remaining factors. 

Next, write $z=y/\sqrt{1+\tau}$ and set
\begin{align}\label{eq:ent-layer-functions}
\Theta(z) = \frac{p_*}{R\Xi(z)}, \qquad v(z) = -a\frac{\Xi'(z)}{\Xi(z)^2}, \qquad k(z) = \frac{v(z)^2}{2c_v}.
\end{align}
Then \eqref{eq:approx} reads
\begin{align}\label{eq:ent-planar-profile}
\begin{aligned}
\widetilde u &= (1+\tau)^{-1/2}v(z), &
\partial_y\widetilde u &= (1+\tau)^{-1}v'(z),\\
\widetilde\theta &= \Theta(z) - (1+\tau)^{-1}k(z), &
\partial_y\widetilde\theta &= (1+\tau)^{-1/2}\Theta'(z) - (1+\tau)^{-3/2}k'(z).
\end{aligned}
\end{align}
Since $\Theta'/\Theta = -\Xi'/\Xi$, expanding the quadratic densities and using Gaussian decay gives $$\|\widetilde{D}(\tau) - D_c(\tau)\|_{L^1(\R)} \le C(1+\tau)^{-3/2}.$$ Every term in both bounds is integrable over $\tau \in (0,\infty)$, so $R_b \in L^1((0,\infty)\times\R)$. Finally,
\[
\|\partial_y u_b(\tau)\|_2^2 \le C\Bigl((1+\tau)^{-3/2} + (1+\tau)^{-2}\log(2+\tau)\Bigr),
\]
which is integrable on $(0,\infty)$ and proves $Q_b \in L^1((0,\infty)\times\R)$.

\end{proof}

\subsection{Concentration on the contact plane}
\begin{Thm}[Leading entropy production and resolved contact layer]\label{thm:leading}
For every $T > 0$ and every measurable $K \subset \R^2$ of finite area,
\begin{equation}\label{eq:ent-smooth-tv}
\bigl|\Sigma^\eps - \widetilde{\Sigma}^\eps\bigr|\bigl([0,T]\times\R\times K\bigr)
\le C_{T,K}\bigl(\eps + B_\eps \eps^{5/4-\eta} + B_\eps^2 \eps^{2-2\eta}\bigr)
\le C_{T,K}\eps,
\end{equation}
where $|\cdot|$ denotes total variation. Moreover, for every compactly supported $C^1$ test function $\varphi$ on $[0,\infty)\times\R^3$,
\begin{equation}\label{eq:ent-leading-rate}
\bigl|\langle \Sigma^\eps, \varphi \rangle - \sqrt{\eps}\langle \Lambda_C, \varphi \rangle\bigr| \le C_\varphi \eps.
\end{equation}
Consequently, $\eps^{-1/2}\Sigma^\eps \rightharpoonup^* \Lambda_C$ locally as Radon measures on $[0,\infty)\times\R^3$ and $\Sigma^\eps \rightharpoonup^* 0$; in particular, $\Lambda_C$ has no initial atom at $t = 0$.

More generally, let $t_\eps \ge 0$ satisfy $t_\eps \to 0$, and let $\widehat{\Sigma}^\eps$ be the entropy production measure of $\widehat{U}^\eps(t,x) = U^\eps(t + t_\eps, x)$. Then
\begin{equation}\label{eq:ent-shifted-rate}
\bigl|\langle \widehat{\Sigma}^\eps, \varphi \rangle - \sqrt{\eps}\langle \Lambda_C, \varphi \rangle\bigr| \le C_\varphi\bigl(\eps + \sqrt{\eps t_\eps}\bigr),
\end{equation}
giving the same leading measure $\Lambda_C$ (with error $O_\varphi(\eps^{3/4})$ when $t_\eps = \sqrt{\eps}$).
\end{Thm}

\begin{proof}

\emph{Step 1.} Changing variables $t = \eps\tau$, $x_1 = \eps y$ gives
\[
\bigl|\Sigma_b^\eps - \widetilde{\Sigma}^\eps\bigr|\bigl([0,T]\times\R\times K\bigr)
\le |K|\eps\|R_b\|_{L^1((0,\infty)\times\R)}.
\]
Combining this with Lemma~\ref{lem:perturbation} proves \eqref{eq:ent-smooth-tv}.

{\emph{Step 2.} With} $x_1=\ell_\eps(t)z${, \eqref{eq:ent-smooth} gives}
\begin{equation}\label{eq:ent-smooth-pairing}
\langle\widetilde\Sigma^\eps,\varphi\rangle
=\sqrt{\eps}\,\kappa\int_0^\infty\!\frac{1}{\sqrt{t+\eps}}\int_{\R^2}\!\int_\R
 H(z)\varphi(t,\ell_\eps(t)z,x_\perp)\,\mathrm{d}z\,\mathrm{d}x_\perp\,\mathrm{d}t .
\end{equation}
{Take $T$ and $K$ so that $\operatorname{supp}\varphi\subset[0,T]\times\Omega_K$. By the mean value theorem,}
\[
\begin{aligned}
&\left|\langle\widetilde\Sigma^\eps,\varphi\rangle
-\sqrt{\eps}J_C\int_0^T\!\int_K
 \frac{\varphi(t,0,x_\perp)}{\sqrt{t+\eps}}\,\mathrm{d}x_\perp\,\mathrm{d}t\right|\\
&\quad\le \kappa |K|\,\|\partial_1\varphi\|_\infty
 \int_0^T \frac{\sqrt{\eps}\,\ell_\eps(t)}{\sqrt{t+\eps}}\,\mathrm{d}t
 \int_\R |z|H(z)\,\mathrm{d}z=\eps\kappa T|K|\,\|\partial_1\varphi\|_\infty
 \int_\R |z|H(z)\,\mathrm{d}z .
\end{aligned}
\]
{For every $\eps>0$,}
\begin{equation}\label{eq:ent-time-kernel}
\int_0^T\!\left(t^{-1/2}-(t+\eps)^{-1/2}\right)\mathrm{d}t
=2(\sqrt{T}+\sqrt \eps-\sqrt{T+\eps})\le2\sqrt \eps.
\end{equation}
Together with \eqref{eq:ent-smooth-tv}, this {gives \eqref{eq:ent-leading-rate}. For any compact $E$ choose a nonnegative compactly supported smooth cutoff $\chi\ge1$ on $E$. Then}
\[
\limsup_{\eps\to0}\eps^{-1/2}\Sigma^\eps(E)
 \le \lim_{\eps\to0}\eps^{-1/2}\langle\Sigma^\eps,\chi\rangle
 =\langle\Lambda_C,\chi\rangle<\infty .
\]
{Uniform approximation on compact supports now gives convergence against} continuous compactly supported tests. Finally, {$\Lambda_C([0,h]\times\Omega_K)=2J_C|K|\sqrt h$.}

{\emph{Step 3.} The thermal part of the planar measure minus $\widetilde\Sigma^\eps$ has density $\eps^{-1}(R_b-Q_b)(t/\eps,x_1/\eps)$. Applying the thermal estimate of Lemma~\ref{lem:perturbation}, we find}
\begin{equation}\label{eq:ent-thermal-tv}
\begin{aligned}
\big| (\Sigma^\eps-\Sigma_v^\eps)-\widetilde\Sigma^\eps\big|([0,T]\times\Omega_K)&\le C_{T,K}\big(B_\eps\eps^{5/4-\eta}+B_\eps^2\eps^{2-2\eta}\big)
   +|K|\eps\|R_b-Q_b\|_1\\
  & \le C_{T,K}\eps .
\end{aligned}
\end{equation}
{Changing variables} $x_1=\ell_\eps(t)z$ {and writing the following norms over} $[0,T]\times\R_z\times K${, we obtain from \eqref{eq:ent-time-kernel} and \eqref{eq:ent-thermal-tv}}
\[
\begin{aligned}
\left\|\frac{\kappa|G^\eps|^2}{\sqrt{t+\eps}}
       -\frac{\kappa H}{\sqrt t}\right\|_1
&\le \left\|\frac{\kappa(|G^\eps|^2-H)}{\sqrt{t+\eps}}\right\|_1
+ \left\|\kappa H\bigl(t^{-1/2}-(t+\eps)^{-1/2}\bigr)\right\|_1\\
&= \eps^{-1/2}\big|(\Sigma^\eps-\Sigma_v^\eps)-\widetilde\Sigma^\eps\big|([0,T]\times\Omega_K) + |K|J_C\int_0^T\bigl(t^{-1/2}-(t+\eps)^{-1/2}\bigr)\,\mathrm{d}t\\
&\le C_{T,K}\sqrt\eps +2|K|J_C\sqrt\eps .
\end{aligned}
\]
{This proves \eqref{eq:ent-resolved}.}

{\emph{Step 4.} Apply \eqref{eq:ent-smooth-tv} on} $[0,T+1]$ {and use the spatial comparison of Step~2 on $[t_\eps,T+t_\eps]$. For $0\le t_\eps\le1$, translation in \eqref{eq:ent-smooth-pairing} gives}
\[
\begin{aligned}
\big|\langle\widehat\Sigma^\eps-\sqrt\eps\,\Lambda_C,\varphi\rangle\big|&\le
 \|\varphi\|_\infty\,|\Sigma^\eps-\widetilde\Sigma^\eps|
 ([t_\eps,T+t_\eps]\times\Omega_K)\\
&\quad+\kappa|K|\|\partial_1\varphi\|_\infty\int_0^T
 \frac{\sqrt\eps\,\ell_\eps(t+t_\eps)}{\sqrt{t+t_\eps+\eps}}\,\mathrm dt
 \int_\R |z|H(z)\,\mathrm dz\\
&\quad+J_C|K|\|\varphi\|_\infty\sqrt\eps
 \int_0^T\!\left(\frac{1}{\sqrt t}-\frac{1}{\sqrt{t+t_\eps+\eps}}\right)\mathrm dt\\
&\le C_\varphi\eps+2J_C|K|\|\varphi\|_\infty\sqrt\eps\sqrt{t_\eps+\eps}
 \le C_\varphi(\eps+\sqrt{\eps t_\eps}),
\end{aligned}
\]
{where the last time integral is bounded by \eqref{eq:ent-time-kernel}.
This proves \eqref{eq:ent-shifted-rate}. The same cutoff and approximation argument gives} the shifted measure limit.
\end{proof}

\subsection{The order-\texorpdfstring{$\eps$}{eps} correction}
By Lemma~\ref{lem:planar-remainder} and the Gaussian decay of $H$, the constants
\begin{equation}\label{eq:ent-constants}
\mathcal{C}_b = \int_0^\infty\int_\R R_b(\tau, y)\,\mathrm{d}y\,\mathrm{d}\tau, \qquad
J_v = \int_0^\infty\int_\R Q_b(\tau, y)\,\mathrm{d}y\,\mathrm{d}\tau, \qquad
m_C = \kappa\int_\R z H(z)\,\mathrm{d}z
\end{equation}
are finite. Write $$\Lambda_0 = \delta_{t=0}\otimes\delta_{x_1=0}\otimes\mathrm{d}x_\perp.$$

\begin{Rem}\label{rem:area}
Define the isobaric entropy density $$\mathcal{S}_p(\rho) = \rho\bigl(c_v\log(p_*/R) - c_p\log\rho\bigr).$$ Equation \eqref{eq:profile} yields
\begin{equation}\label{eq:ent-area-identities}
\int_\R \bigl(\Xi(z) - \rho^C(z)\bigr)\,\mathrm{d}z = 0, \qquad
J_C = \frac{1}{2}\int_\R \bigl(\mathcal{S}_p(\Xi(z)) - \mathcal{S}_p(\rho^C(z))\bigr)\,\mathrm{d}z.
\end{equation}
Indeed, integrating $a(\Xi'/\Xi)' + z\Xi'/2 = 0$ over $\R$ gives $\int_\R z\Xi'(z)\,\mathrm{d}z = 0$, which integrates by parts to the first identity. Multiplying \eqref{eq:profile} by $\log\Xi$ and integrating by parts gives
\[
a\int_\R \left(\frac{\Xi'}{\Xi}\right)^2\mathrm{d}z
= \frac{1}{2}\int_\R z\Xi'\log\Xi\,\mathrm{d}z
= -\frac{1}{2}\int_\R \bigl(\Xi\log\Xi - \rho^C\log\rho^C\bigr)\,\mathrm{d}z.
\]
Using $\kappa/a = c_p$ and the mass identity yields the second formula in \eqref{eq:ent-area-identities}, with all boundary terms vanishing by Gaussian decay.
\end{Rem}

\begin{Lem}\label{lem:atom-coefficient}
Let $\mathcal{S}(\mathcal{U}) = \rho s(\rho,\theta)$ be the physical entropy density in the planar conservative variables of Section~\ref{sec:fixed}, and let $\mathcal{U}^C$ be the conservative form of $U^C$. The initial entropy excess per unit transverse area,
\[
\mathcal{I}_0 = \int_\R \bigl[\mathcal{S}\bigl(\widetilde{\mathcal{U}}(0,y)\bigr) - \mathcal{S}(\mathcal{U}^C(y))\bigr]\,\mathrm{d}y,
\]
converges absolutely. With $\mathcal{C}_b$ as in \eqref{eq:ent-constants}, we have
\begin{equation}\label{eq:contact-atom-explicit}
\mathcal{C}_b - 2J_C = -\mathcal{I}_0.
\end{equation}
\end{Lem}

\begin{proof}
\emph{Step 1.} 
Choose an even cutoff $\chi \in C_c^\infty(\R)$ with $0 \le \chi \le 1$ and $\chi = 1$ in a neighborhood of $0$. Define $\chi_L(y) = \chi(y/L)$. In coordinates $(\rho,\rho u,E)$, the entropy gradient is
\[
D\mathcal S=\left(s-c_p+\frac{u^2}{2\theta},\,-\frac{u}{\theta},\,\frac{1}{\theta}\right).
\]
Both $D\mathcal{S}$ and $D^2\mathcal{S}$ are bounded on the compact range of states under consideration. The conservative states lie in a compact subset of the convex domain $\{\rho > 0,\, E > |\rho u|^2/(2\rho)\}$, so Taylor's formula gives
\[
\mathcal{S}(\mathcal{U}_b) - \mathcal{S}(\widetilde{\mathcal{U}}) = D\mathcal{S}(\widetilde{\mathcal{U}})\mathcal{Y}_y + \mathcal{E}_2, \qquad |\mathcal{E}_2| \le C|\mathcal{Y}_y|^2,
\]
where $\mathcal{Y}_y = \mathcal{U}_b - \widetilde{\mathcal{U}}$.
Integrating by parts against $\chi_L$ yields
\[
\int_\R \chi_L D\mathcal{S}(\widetilde{\mathcal{U}})\mathcal{Y}_y\,\mathrm{d}y
= -\int_\R \chi_L \partial_y\bigl[D\mathcal{S}(\widetilde{\mathcal{U}})\bigr]\mathcal{Y}\,\mathrm{d}y
- \int_\R \chi_L' D\mathcal{S}(\widetilde{\mathcal{U}})\mathcal{Y}\,\mathrm{d}y.
\]
{The chain rule and Cauchy--Schwarz imply}
\begin{align*}
\big\|\partial_y[D\mathcal S(\widetilde{\mathcal U})]\mathcal Y\big\|_{L^1(\R)}&\le C\|\partial_y\widetilde{\mathcal U}\|_2\|\mathcal Y\|_2, \\   
\left|\int_\R\chi_L' D\mathcal S(\widetilde{\mathcal U})\mathcal Y\,\mathrm{d}y\right|
&\le C L^{-1/2}\|\chi'\|_2\|\mathcal Y\|_2\longrightarrow0
\  (L\to\infty).
\end{align*}

At each fixed $\tau$ the difference $\mathcal S(\widetilde{\mathcal U})-\mathcal S(\mathcal U^C)$ is integrable by the Gaussian bounds. 
 Thus the cutoff entropy excess
\[
\mathcal{I}_b(\tau) = \lim_{L\to\infty}\int_\R \chi_L(y)\bigl[\mathcal{S}(\mathcal{U}_b(\tau,y)) - \mathcal{S}(\mathcal{U}^C(y))\bigr]\,\mathrm{d}y
\]
exists and satisfies
\begin{equation}\label{eq:contact-atom-excess-error}
\begin{aligned}
&\left|\mathcal{I}_b(\tau) - \int_\R \bigl[\mathcal{S}(\widetilde{\mathcal{U}}(\tau,y)) - \mathcal{S}(\mathcal{U}^C(y))\bigr]\,\mathrm{d}y\right| \le C\|\widetilde{\mathcal{U}}_y\|_2 \|\mathcal{Y}\|_2 + C\|\mathcal{Y}_y\|_2^2\\
&\qquad \le C\Bigl((1+\tau)^{-1/4}\sqrt{\log(2+\tau)} + (1+\tau)^{-1}\log(2+\tau)\Bigr) = o(1).
\end{aligned}
\end{equation}
{In particular, this argument does not require $\mathcal{U}_b - \widetilde{\mathcal{U}} \in L^1(\R)$.}

\emph{Step 2.} 
For $\Theta$ and $k$ in \eqref{eq:ent-layer-functions}, \eqref{eq:ent-planar-profile} and \eqref{eq:ent-area-identities} give the exact identity
\begin{align*}
\int_\R\bigl[\mathcal S(\widetilde{\mathcal U}(\tau,y))-\mathcal S(\mathcal U^C(y))\bigr]\,\mathrm{d}y-2J_C\sqrt{1+\tau}=c_v\sqrt{1+\tau}\int_\R\Xi(z)\log\!\left(1-\frac{k(z)}{(1+\tau)\Theta(z)}\right)\,\mathrm{d}z.
\end{align*}
{Small wave strength ensures $0\le k/\Theta\le1/2$. The inequality $|\log(1-r)|\le2r$ on $[0,1/2]$ and the Gaussian bound for $k$ give}
\[
c_v\sqrt{1+\tau}\int_\R\Xi(z)\left|\log\!\left(1-\frac{k(z)}{(1+\tau)\Theta(z)}\right)\right|\,\mathrm{d}z
\le \frac{2c_v}{\sqrt{1+\tau}}\int_\R\frac{\Xi k}{\Theta}\,\mathrm{d}z\le \frac{C}{\sqrt{1+\tau}}.
\]
Combining this with \eqref{eq:contact-atom-excess-error} and \eqref{eq:ent-area-identities} yields
\begin{equation}\label{eq:contact-atom-large-time-excess}
\mathcal{I}_b(\tau) = 2J_C\sqrt{1+\tau} + o(1) \qquad (\tau \to \infty).
\end{equation}

\emph{Step 3.} Test the planar balance \eqref{eq:entropy} at $\eps=1$ against $\chi_L$. Its flux satisfies
\[
\|\rho_b u_b s_b-\kappa\partial_y\log\theta_b\|_2
\le C\bigl(\|z_b\|_2+\|\widetilde u\|_2+\|\partial_y U_b\|_2\bigr).
\]
{By \eqref{eq:in-b2}, \eqref{eq:in-grad}, and \eqref{eq:ent-planar-profile}, on each finite interval} $[0,\tau]$,
\begin{align*}
&\left|\int_0^\tau\int_\R\chi_L'(y)\bigl(\rho_bu_bs_b-\kappa\partial_y\log\theta_b\bigr)\,\mathrm{d}y\,\mathrm{d}r\right|\\
&\qquad\le L^{-1/2}\|\chi'\|_2\int_0^\tau\|\rho_bu_bs_b-\kappa\partial_y\log\theta_b\|_2\,\mathrm{d}r
\le C_\tau L^{-1/2}\longrightarrow0 .
\end{align*}
{Since $\mathcal I_b(0)=\mathcal I_0$, we obtain}
\[
\mathcal{I}_b(\tau) - \mathcal{I}_0 = \int_0^\tau\int_\R D_b(r, y)\,\mathrm{d}y\,\mathrm{d}r.
\]
Since $\int_\R D_c(r, y)\,\mathrm{d}y = J_C(1+r)^{-1/2}$, subtracting the integral of $D_c$ gives
\[
\int_0^\tau\int_\R (D_b - D_c)(r, y)\,\mathrm{d}y\,\mathrm{d}r = \mathcal{I}_b(\tau) - \mathcal{I}_0 - 2J_C\bigl(\sqrt{1+\tau} - 1\bigr).
\]
Letting $\tau \to \infty$ and using \eqref{eq:contact-atom-large-time-excess} proves \eqref{eq:contact-atom-explicit}. Moreover, inserting $\widetilde\theta(0) = \Theta - v^2/(2c_v)$ into $\mathcal{I}_0$ and using \eqref{eq:ent-area-identities} yields
\[
\mathcal{C}_b = -c_v\int_\R \Xi(z)\log\!\left(1 - \frac{v(z)^2}{2c_v\Theta(z)}\right)\mathrm{d}z > 0.
\]
\end{proof}

\begin{Prop}\label{prop:next}
Consider the unshifted solution family $U^\eps$. Then
\begin{equation}\label{eq:ent-next-limit}
\frac{\Sigma^\eps - \sqrt{\eps}\,\Lambda_C}{\eps}
\longrightarrow -\mathcal{I}_0\Lambda_0 - m_C\,\mathrm{d}t\otimes\delta'_{x_1=0}\otimes\mathrm{d}x_\perp
\qquad\text{in }\mathcal{D}'\bigl([0,\infty)\times\R^3\bigr),
\end{equation}
where $\mathcal{I}_0$ is given by Lemma~\ref{lem:atom-coefficient} and the time measure in the dipole term is supported in $[0,\infty)$. Moreover, $m_C \neq 0$ for every nontrivial contact wave. For the viscous production alone, one has
\begin{equation}\label{eq:ent-viscous-atom}
\eps^{-1}\Sigma_v^\eps \rightharpoonup^* J_v\Lambda_0 \qquad (J_v > 0)
\end{equation}
locally as nonnegative Radon measures on $[0,\infty)\times\R^3$. Consequently, the viscous entropy production is of order $O(\eps)$ on compact sets and concentrates at the initial plane $\{t = 0, x_1 = 0\}$.
\end{Prop}

\begin{proof}
\emph{Step 1.} Choose $\varphi \in C_c^\infty([0,\infty)\times\R^3)$,  extended smoothly across the hyperplane $\{t=0\}$. Lemma~\ref{lem:planar-remainder}, together with the dominated convergence theorem, gives
\[
\eps^{-1}\langle \Sigma_b^\eps - \widetilde{\Sigma}^\eps, \varphi \rangle
= \int_0^\infty\int_\R\int_{\R^2} R_b(\tau, y)\varphi(\eps\tau, \eps y, x_\perp)\,\mathrm{d}x_\perp\,\mathrm{d}y\,\mathrm{d}\tau
\longrightarrow \mathcal{C}_b\langle \Lambda_0, \varphi \rangle.
\]
Expanding $\varphi(t, \ell_\eps(t)z, x_\perp)$ to first order in $x_1$ with a quadratic remainder, and using the finite second moment of $H$, gives
\[
\langle \widetilde{\Sigma}^\eps, \varphi \rangle
= \sqrt{\eps}\,J_C\int_0^\infty (t+\eps)^{-1/2} g(t)\,\mathrm{d}t
+ \eps m_C\int_0^\infty\int_{\R^2} \partial_1\varphi(t, 0, x_\perp)\,\mathrm{d}x_\perp\,\mathrm{d}t + O_\varphi(\eps^{3/2}),
\]
where $g(t) = \int_{\R^2} \varphi(t, 0, x_\perp)\,\mathrm{d}x_\perp$. Integration by parts in time yields
\begin{align*}
\int_0^\infty \bigl((t+\eps)^{-1/2} - t^{-1/2}\bigr)g(t)\,\mathrm{d}t
&= -2\sqrt{\eps}\,g(0) - 2\int_0^\infty \bigl(\sqrt{t+\eps} - \sqrt{t}\bigr)g'(t)\,\mathrm{d}t\\
&= -2\sqrt{\eps}\,g(0) + O_\varphi(\eps).
\end{align*}
Combining the last three displays with \eqref{eq:contact-atom-explicit} proves \eqref{eq:ent-next-limit} for $\Sigma_b^\eps$, where the minus sign in the dipole term comes from $\langle \delta'_{x_1=0}, \varphi \rangle = -\partial_1\varphi(t,0,x_\perp)$. By Lemma~\ref{lem:perturbation} and $\eta < 1/8$, we have $\eps^{-1}|\Sigma^\eps - \Sigma_b^\eps| \to 0$ locally in total variation, establishing \eqref{eq:ent-next-limit} for $\Sigma^\eps$.

\emph{Step 2.} To check that $m_C \neq 0$, write $w = \Xi'/\Xi$. From \eqref{eq:profile}, $z w^2 = -a(w^2)'/\Xi$, so integration by parts gives
\[
m_C = \kappa\int_\R z w^2\,\mathrm{d}z = -\kappa a\int_\R \frac{w^3}{\Xi}\,\mathrm{d}z.
\]
Since $w$ has constant nonzero sign for a nontrivial contact wave, $m_C \neq 0$, so the second term in \eqref{eq:ent-next-limit} is a genuine distribution of order one.

\emph{Step 3.}  For every continuous compactly supported $\varphi$, the planar viscous production at the scale $\eps^{-1}$ {has the limit}
\[
\int_0^\infty\int_\R\int_K Q_b(\tau,y)\varphi(\eps\tau,\eps y,x_\perp)\,\mathrm{d}x_\perp\,\mathrm{d}y\,\mathrm{d}\tau
\longrightarrow J_v\langle\Lambda_0,\varphi\rangle
\]
{by} $Q_b\in L^1$ {in Lemma~\ref{lem:planar-remainder}. The viscous part of \eqref{eq:ent-perturbation-tv} extends this limit to $\Sigma_v^\eps$. By \eqref{eq:ent-layer-functions}, $u_b(0,y)=v(y)$ is nonzero and tends to zero at both ends, so $\|v'\|_2>0$. By strong continuity in Lemma~\ref{lem:background}, some $r_0>0$ satisfies $\inf_{0\le r\le r_0}\|\partial_y u_b(r)\|_2\ge\|v'\|_2/2$. Therefore}
\[
J_v\ge\frac{\nu}{\|\theta_b\|_\infty}\int_0^{r_0}\|\partial_y u_b(r)\|_2^2\,\mathrm{d}r
\ge\frac{\nu r_0}{4\|\theta_b\|_\infty}\|v'\|_2^2>0.
\]
\end{proof}

\begin{Rem}\label{rem:next-dependence}
The order-$\eps$ expansion \eqref{eq:ent-next-limit} depends on the unshifted initial layer \eqref{eq:data}. Shifting by $t_\eps = \sqrt{\eps}$, for instance, alters the leading temporal approximation already at order $\eps^{3/4}$ (see \eqref{eq:ent-shifted-rate}), ahead of the order-$\eps$ scale in \eqref{eq:ent-next-limit}.
\end{Rem}

\subsection{Passage to the Euler balances}
\begin{Cor}\label{cor:flux}
On every compact spacetime set $K_0 \subset [0,\infty)\times\R^3$,
\begin{equation}\label{eq:ent-flux-bound}
\|\eps S(u^\eps)\|_{L^1(K_0)} + \|\eps\kappa\nabla\theta^\eps\|_{L^1(K_0)} \le C_{K_0}\eps.
\end{equation}
The same bound holds for the shifted families of Theorem~\ref{thm:leading}. Consequently, the weak mass, momentum, total energy, and entropy balances of \eqref{eq:nsf} converge to those of the stationary Euler contact discontinuity $U^C$, including its initial trace.
\end{Cor}

\begin{proof}
Enclose $K_0$ in $[0,T]\times\Omega$, where $\Omega=(-L,L)\times K \subset \R^3$ is a bounded box. Write $U^\eps = \widetilde{U}^\eps + (U_b^\eps - \widetilde{U}^\eps) + Z^\eps$ and set $\tau=t/\eps$. 
 By \eqref{eq:approx-derivatives}, rescaling the planar profile in $x_1$ gives
\[
\|\nabla\widetilde U^\eps(t)\|_{L^1(\Omega)}
 \le |K|\int_\R|\partial_{y_1}\widetilde U(\tau,y_1)|\,\mathrm dy_1
 \le C_K\delta(1+\tau)^{-1/2}\int_\R e^{-c y_1^2/(1+\tau)}\,\mathrm dy_1
 \le C_K\delta .
\]
{For the two perturbations in \eqref{eq:lim-three-errors}, the one- and three-dimensional changes of variables give, by \eqref{eq:in-b2} and \eqref{Ze},}
\begin{align*}
\|\nabla(U_b^\eps-\widetilde U^\eps)(t)\|_{L^1(\Omega)}
 &\le |\Omega|^{1/2}|K|^{1/2}\eps^{-1/2}\|\partial_{y_1}z_b(\tau)\|_2\le C_\Omega\sqrt{\delta}\,\eps^{-1/2}(1+\tau)^{-1}\sqrt{\log(2+\tau)},\\
\|\nabla Z^\eps(t)\|_{L^1(\Omega)}
 &\le |\Omega|^{1/2}\|\nabla Z^\eps(t)\|_2
 \le C_\Omega B_\eps\eps^{1/2}(1+\tau)^\eta .
\end{align*}
{Since $(2+\tau)/(1+\tau)\le2$, the two time integrals satisfy}
\begin{align}
\int_0^T \eps^{-1/2}(1+t/\eps)^{-1}\sqrt{\log(2+t/\eps)}\,\mathrm dt
 &=\eps^{1/2}\int_0^{T/\eps}\frac{\sqrt{\log(2+\tau)}}{1+\tau}\,\mathrm d\tau\notag\\
 &\le \frac43\eps^{1/2}
 \left\{[\log(2+T/\eps)]^{3/2}-(\log 2)^{3/2}\right\},\label{eq:flux-time-log}\\
B_\eps\eps^{1/2}\int_0^T(1+t/\eps)^\eta\,\mathrm dt
 &=\frac{B_\eps\eps^{3/2}}{1+\eta}
 \left[(1+T/\eps)^{1+\eta}-1\right]\le C_T B_\eps\eps^{1/2-\eta}.\label{eq:flux-time-power}
\end{align}
{Combining \eqref{eq:flux-time-log} and \eqref{eq:flux-time-power} with the profile bound gives}
\[
\int_0^T\|\nabla U^\eps(t)\|_{L^1(\Omega)}\,\mathrm dt
\le C_{T,\Omega}\left(1+
  \sqrt{\delta}\,\eps^{1/2}[\log(2+T/\eps)]^{3/2}
  +B_\eps\eps^{1/2-\eta}\right)
\le C_{T,\Omega}.
\]
{The uniform state bounds give the pointwise inequality}
\[
 |S(u^\eps)|+|S(u^\eps)u^\eps|
 +\kappa|\nabla\theta^\eps|+\kappa|\nabla\log\theta^\eps|
 \le C|\nabla U^\eps|.
\]
Multiplication by $\eps$ and integration give \eqref{eq:ent-flux-bound}. For the energy and entropy fluxes this gives
\[
\begin{aligned}
 \|\eps[S(u^\eps)u^\eps+\kappa\nabla\theta^\eps]\|_{L^1(K_0)}
 +\|\eps\kappa\nabla\log\theta^\eps\|_{L^1(K_0)}\le C\eps\int_0^T\|\nabla U^\eps(t)\|_{L^1(\Omega)}\,\mathrm dt
 \le C_{K_0}\eps .
\end{aligned}
\]
For $0\le t_\eps\le1$ the shifted fluxes satisfy the same estimate, since  the change of variables $r=t+t_\eps$ gives
\[
 \int_0^T\|\nabla\widehat U^\eps(t)\|_{L^1(\Omega)}\,\mathrm dt
 \le\int_0^{T+1}\|\nabla U^\eps(r)\|_{L^1(\Omega)}\,\mathrm dr\le C_{T+1,\Omega}.
\]

Turning to the entropy balance, we combine \eqref{eq:entropy} with the production measure in \eqref{eq:entropy-measures}; the required distributional identity is justified by the strong regularity and uniform positivity. Now fix $0<h<T$ and $0\le t_\eps\le1$. The uniform state bounds together with Proposition~\ref{prop:sharp-Lp} (applied with $p=1$) imply 
\[
 \int_0^T\|U^\eps(t+t_\eps)-U^C\|_{L^1(\Omega)}\,\mathrm dt
 \le C_\Omega h+T\sup_{h\le r\le T+1}\|U^\eps(r)-U^C\|_{L^1(\Omega)}
 \le C_\Omega h+C_{h,T,\Omega}\sqrt{\eps}.
\]
Taking first $\eps\to0$ and then $h\rightarrow0$ gives local space-time $L^1$ convergence, including $t_\eps=0$.

{At $t=0$ the unshifted trace follows from \eqref{eq:lim-initial-trace}. For the shifted trace, put $r=t_\eps\le1$. By \eqref{eq:lim-perturbation}, \eqref{eq:in-b2}, and the Gaussian bounds \eqref{eq:profile-gaussian}, \eqref{eq:lim-gaussian}, and \eqref{eq:lim-explicit-profile},}
\begin{align*}
 \|Z^\eps(r)\|_{L^1(\Omega)}
 &\le C_\Omega B_\eps\eps^{3/2}(1+r/\eps)^{1/2+\eta}
 \le C_\Omega B_\eps\eps^{1-\eta},\\
 \|U_b^\eps(r)-\widetilde U^\eps(r)\|_{L^1(\Omega)}
 &\le C_\Omega\sqrt{\eps}\,\|z_b(r/\eps)\|_2
 \le C_\Omega\sqrt{\eps\delta},\\
 \|\widetilde U^\eps(r)-V^\eps(r)\|_{L^1(\Omega)}
 &\le C_K\delta(1+r/\eps)^{-1/2}\ell_\eps(r)=C_K\delta\eps,\\
 \|V^\eps(r)-U^C\|_{L^1(\Omega)}&\le C_K\delta\ell_\eps(r).
\end{align*}
{By \eqref{eq:lim-three-errors}, the sum of these bounds tends to zero. On the compact positive state set the conservative variables, Euler fluxes, and entropy pair depend Lipschitz continuously on $U$. Their local $L^1$ convergence, \eqref{eq:ent-flux-bound}, and the vanishing entropy production in Theorem~\ref{thm:leading} give all four weak balances for $U^C$ with its initial trace.}
\end{proof}

\begin{Rem}\label{rem:flux-vs-entropy}
While the dissipative fluxes vanish at the linear rate $O(\eps)$ in $L^1_{\mathrm{loc}}$ (Corollary~\ref{cor:flux}), the quadratic entropy production measure $\Sigma^\eps$ vanishes more slowly, at rate $O(\sqrt{\eps})$, because $|\nabla\log\theta^\eps|$ concentrates at amplitude $O(\ell_\eps(t)^{-1}) = O((\eps t)^{-1/2})$ inside a diffusive layer of thickness $\ell_\eps(t) = \sqrt{\eps(t+\eps)}$.
\end{Rem}

{\bf {Funding.}} The research of Guiqiong Gong was supported in part by the Natural Science Foundation of Sichuan Province Grant No.2025ZNSFSC0068. The research of Lin He was supported in part by the National Key R\&D Program of China Grant No. 2022YFA1007700, and the National Natural Science Foundation of China Grant No.12371223 and No.12631009, and the Natural Science Foundation of Sichuan Province Grant No. 2026NSFSC0009. Lingjun Liu and Shu Wang were supported by the National Natural Science Foundation of China under Grant Nos. 12601398 and 12671268, respectively.

{\bf {Data availability.}}
No data were used for the research described in the article.

{\bf {Conflict of interest.}} The authors declare that they have no conflict of interest.

\end{document}